\documentclass[11pt,reqno]{amsart}
\usepackage{amssymb}
\usepackage{amsmath}
\usepackage{amsfonts}

\newtheorem{theorem}{Theorem}
\theoremstyle{plain}

\newtheorem{corollary}{Corollary}

\newtheorem{lemma}{Lemma}

\newtheorem{proposition}{Proposition}
\newtheorem{remark}{Remark}

\numberwithin{equation}{section}
\input{tcilatex}
\makeatletter
\@namedef{subjclassname@2020}{2020 Mathematics Subject Classification}
\makeatother

\begin{document}
\title[Wave equation with nonlinear time dependent damping]{Decay of energy
for wave equations with a nonlinear time dependent damping}
\author{M. Daoulatli}
\address{Basic Sciences department, Preparatory year \& supporting studies,
Imam Abdulrahman Bin Faisal University, Po Box 1982, Dammam 31441, Saudi
Arabia.}
\email[M. Daoulatli]{mdaoulatli@iau.edu.sa}
\date{\today }
\subjclass[2020]{Primary: 35L05, 35B40; Secondary: 35L71, 35B35, 93D15}
\keywords{Wave equation, nonlinear damping, time dependent damping, energy
decay, exterior domain, overdamping}
\thanks{}

\begin{abstract}
We study the energy decay of solutions to the wave equation in an exterior
domain (or on a half-line) with a nonlinear damping term $a(x)\omega
(t)\left\vert \partial _{t}u\right\vert ^{r-1}\partial _{t}u$, $1<r<1+\frac{2%
}{d}$, where $a\left( x\right) =1$ outside a ball and the coefficient $%
\omega $ models a friction or a feedback gain that varies in time. For
compactly supported smooth initial data we prove that the energy decays like 
$\left( 1+\int_{0}^{t}\rho (s)ds\right) ^{-\gamma }$, where $\rho =\omega $
if $\omega $ is non-increasing and $\rho =\omega ^{-1}$ if $\omega $ is
non-decreasing, and we describe the admissible exponents $\gamma $ by two
explicit integrability conditions. Unbounded coefficients are allowed,
provided $\int_{0}^{\infty }\omega ^{-1}ds=\infty $ and $\omega $ grows
slowly enough for the second integrability condition to hold; for $\omega
\left( t\right) =\left( 1+t\right) ^{\alpha }$, $\alpha >0$, this requires $%
\alpha $ to lie below an explicit threshold. For $\omega \left( t\right)
=\left( 1+t\right) ^{\alpha }$ the admissible range depends on $\alpha $: a
decaying coefficient restricts the range of exponents $r$ to $r<1+\frac{%
2\left( 1+\alpha \right) }{d}$. We also show that the condition $%
\int_{0}^{\infty }\omega ds=\infty $ cannot be dropped when $\omega $ is
non-increasing.
\end{abstract}

\maketitle

\section{Introduction and statement of the results}

Let $O$ be a compact domain of $\mathbb{R}^{d}$, $d\geq 1$, with $%
C^{\infty }$ boundary $\Gamma $ and $\Omega =\mathbb{R}^{d}\backslash O$. If 
$d=1$, we also allow $\Omega =\left( -\infty ,b\right) $ or $\Omega =\left(
b,\infty \right) $ with $\left\vert b\right\vert <r_{0}$, where $r_{0}$ is
given in \textbf{(A1)} below; in this case $\Gamma =\left\{ b\right\} $.
Consider the following wave equation with a nonlinear time dependent damping 
\begin{equation}
\left\{ 
\begin{array}{lc}
\partial _{t}^{2}u-\Delta u+a(x)\omega \left( t\right) \left\vert \partial
_{t}u\right\vert ^{r-1}\partial _{t}u=0 & \text{in }\mathbb{R}_{+}\times
\Omega , \\ 
u=0 & \text{on }\mathbb{R}_{+}\times \Gamma , \\ 
u\left( 0,x\right) =u_{0}\quad \text{ and }\quad \partial _{t}u\left(
0,x\right) =u_{1}, & 
\end{array}%
\right.  \label{system intro}
\end{equation}%
where $\Delta =\func{div}\left( \nabla \cdot \right) $ and%
\begin{equation*}
1<r<1+\frac{2}{d}.
\end{equation*}%
Throughout the paper we use the following assumptions.

\medskip

\noindent \textbf{(A1)} $a\in L^{\infty }\left( \Omega \right) $ is a
non-negative, uniformly continuous function and there exists $r_{0}>0$ such
that $a\left( x\right) =1$ for $x\in \Omega $, $\left\vert x\right\vert \geq
r_{0}$. We assume $O\subset B_{r_{0}}$.

\medskip

\noindent \textbf{(A2)} (Geometric control condition) There exists $T_{0}>0$
such that every generalized bicharacteristic of $\partial _{t}^{2}-\Delta $
in $\mathbb{R}\times \Omega $ (in the sense of Melrose and Sj\"{o}strand 
\cite{MS}) meets the set $\mathbb{R}\times \left\{ x\in \Omega ;~a\left(
x\right) >0\right\} $ at some time $t\in \left( 0,T_{0}\right) $. As in \cite%
{blr}, we assume that $\Gamma $ has no contact of infinite order with its
tangents. We set $T_{\ast }=2\max \left( T_{0},r_{0}\right) .$ When $d=1$,
assumption \textbf{(A2)} is automatically satisfied with $T_{0}=4r_{0}$: the
generalized bicharacteristics are the lines $x\pm t$, reflected at the points of $\Gamma $, and a ray starting in $\Omega \cap
\left( -r_{0},r_{0}\right) $ is reflected at most once and reaches the set $%
\left\{ \left\vert x\right\vert \geq r_{0}\right\} $ within time $4r_{0}$.

\medskip

\noindent \textbf{(A3)} $\omega \in C^{2}\left( [0,\infty )\right) $ is a
positive monotone function such that $\omega ^{\prime }/\omega $ is bounded
on $[0,\infty )$ ($\omega $ itself may be unbounded). We set%
\begin{equation*}
\rho \left( t\right) =\left\{ 
\begin{array}{ll}
\omega \left( t\right) & \text{if }\omega \text{ is non-increasing,} \\ 
\left( \omega \left( t\right) \right) ^{-1} & \text{if }\omega \text{ is
non-decreasing,}%
\end{array}%
\right. \qquad \Lambda \left( t\right) =1+\int_{0}^{t}\rho \left( s\right)
ds,
\end{equation*}%
and we assume that $\rho \in C^{2}\left( [0,\infty )\right) $ and that there
exists $M>0$ such that%
\begin{equation}
\int_{0}^{\infty }\rho \left( s\right) ds=\infty ,\quad \rho \left( t\right)
\rho ^{\prime \prime }\left( t\right) \geq \left( \rho ^{\prime }\left(
t\right) \right) ^{2},\quad \left\vert \rho ^{\prime \prime }\left( t\right)
\right\vert \leq M\left\vert \rho ^{\prime }\left( t\right) \right\vert
,\quad t\geq 0.  \label{hyp rho}
\end{equation}

\medskip

In both cases of \textbf{(A3)}, $\rho $ is positive and non-increasing, and%
\begin{equation}
\left( \omega \rho ^{r}\right) ^{\prime }\leq 0\quad \text{on }[0,\infty ).
\label{omega rho r}
\end{equation}%
Indeed, if $\omega $ is non-increasing then $\omega \rho ^{r}=\omega ^{r+1}$%
, and if $\omega $ is non-decreasing then $\omega \rho ^{r}=\omega ^{1-r}$
and $r>1$. When $\omega $ is non-decreasing, the first condition in $\left( %
\ref{hyp rho}\right) $ reads $\int_{0}^{\infty }\omega ^{-1}\left( s\right)
ds=\infty $, that is, the damping is not too strong (no overdamping). The
second condition in $\left( \ref{hyp rho}\right) $ means that $\log \rho $
is convex. It implies that $\rho ^{\prime \prime }\geq 0$ and that $\rho
^{\prime }/\rho $ is non-decreasing; since $\rho ^{\prime }\leq 0$, $\rho >0$
and $\int_{0}^{\infty }\rho =\infty $, we deduce that%
\begin{equation}
\underset{t\rightarrow \infty }{\lim }\rho ^{\prime }\left( t\right) =%
\underset{t\rightarrow \infty }{\lim }\frac{\rho ^{\prime }\left( t\right) }{%
\rho \left( t\right) }=0\quad \text{and}\quad \left\vert \frac{\rho ^{\prime
}\left( t\right) }{\rho \left( t\right) }\right\vert \leq \left\vert \frac{%
\rho ^{\prime }\left( 0\right) }{\rho \left( 0\right) }\right\vert ,\quad
t\geq 0.  \label{rho prime limit}
\end{equation}%
(If $\rho ^{\prime }/\rho \rightarrow L<0$, then $\rho $ would decay
exponentially and $\int_{0}^{\infty }\rho <\infty $.) In this paper we deal
with real solutions, the general case can be treated in the same way. With
the system $\left( \ref{system intro}\right) $ we associate the energy
functional given by%
\begin{equation}
E_{u}\left( t\right) =\frac{1}{2}\dint_{\Omega }\left\vert \nabla u\left(
t,x\right) \right\vert ^{2}+\left\vert \partial _{t}u\left( t,x\right)
\right\vert ^{2}dx.  \label{energy expression}
\end{equation}

Under our assumptions, we know (see \cite[Theorem 1.1 and Section 1.5]{lions
straus}, applied on every interval $\left[ 0,T\right] $ with $h_{0}=0$ and $%
h_{1}\left( x,t\right) =a\left( x\right) \omega \left( t\right) $, which is
non-negative and bounded on $\Omega \times \left[ 0,T\right] $ and satisfies 
$\left\vert \partial _{t}h_{1}\right\vert \leq \sup_{s\geq 0}\left\vert
\omega ^{\prime }/\omega \right\vert h_{1}$; uniqueness is proved in \cite[%
Section 1.3]{lions straus}; the $H^{2}$ regularity follows from elliptic
regularity, since $\Delta u=\partial _{t}^{2}u+a\omega \left\vert \partial
_{t}u\right\vert ^{r-1}\partial _{t}u\in L_{loc}^{\infty }\left( \mathbb{R}%
_{+},L^{2}\left( \Omega \right) \right) $) that for $\left(
u_{0},u_{1}\right) \in \left( H^{2}\left( \Omega \right) \cap
H_{0}^{1}\left( \Omega \right) \right) \times H_{0}^{1}\left( \Omega \right) 
$ the solution satisfies%
\begin{equation*}
u\in L_{loc}^{\infty }\left( \mathbb{R}_{+},H^{2}\left( \Omega \right)
\right) \cap W_{loc}^{1,\infty }\left( \mathbb{R}_{+},H_{0}^{1}\left( \Omega
\right) \right) .
\end{equation*}%
Moreover, if the support of the initial data is contained in a ball $%
B_{R_{1}}=\left\{ x\in \mathbb{R}^{d};~\left\vert x\right\vert
<R_{1}\right\} ,$ then the support of $u\left( t\right) $ is contained in $%
B_{R_{1}+t}$ (finite speed of propagation, see Lemma \ref{lemma finite speed}
and Corollary \ref{corollary support} below). Furthermore, the solution
satisfies the energy identity%
\begin{equation}
E_{u}\left( t\right) -E_{u}\left( s\right) =-\dint_{s}^{t}\omega \left( \tau
\right) \dint_{\Omega }a(x)\left\vert \partial _{t}u\right\vert ^{r+1}\left(
\tau ,x\right) dxd\tau ,  \label{energy estimate intro}
\end{equation}%
for all $t\geq s\geq 0.$ We will also use the following higher order
estimate. We set%
\begin{equation}
\mathcal{E}_{1}=\left\Vert \Delta u_{0}\right\Vert _{L^{2}}^{2}+\left\Vert
\nabla u_{1}\right\Vert _{L^{2}}^{2}+\left\Vert u_{1}\right\Vert
_{L^{2r}}^{2r}+E_{u}\left( 0\right) .  \label{E1}
\end{equation}%
Note that $2r<\frac{2d}{d-2}$ when $d\geq 3$, so that $u_{1}\in H^{1}\left(
\Omega \right) $ implies $u_{1}\in L^{2r}\left( \Omega \right) $.

\begin{lemma}
\label{lemma high energy}Let $u$ be the solution of $\left( \ref{system
intro}\right) $ with initial data $\left( u_{0},u_{1}\right) \in \left(
H^{2}\left( \Omega \right) \cap H_{0}^{1}\left( \Omega \right) \right)
\times H_{0}^{1}\left( \Omega \right) $. Then%
\begin{equation}
\left\Vert \nabla \partial _{t}u\right\Vert _{L^{\infty }\left( \mathbb{R}%
_{+},L^{2}\left( \Omega \right) \right) }^{2}+\left\Vert \partial
_{t}^{2}u\right\Vert _{L^{\infty }\left( \mathbb{R}_{+},L^{2}\left( \Omega
\right) \right) }^{2}\leq C\mathcal{E}_{1},  \label{hight energy inequality}
\end{equation}%
where $C$ depends only on $\left\Vert a\right\Vert _{L^{\infty }},$ $\omega
\left( 0\right) $ and $\sup_{t\geq 0}\left\vert \omega ^{\prime }\left(
t\right) /\omega \left( t\right) \right\vert $. Consequently, with $p $
defined in $\left( \ref{p definition}\right) $ below,%
\begin{equation}
\left\Vert \partial _{t}u\right\Vert _{L^{\infty }\left( \mathbb{R}%
_{+},L^{p}\left( \Omega \right) \right) }^{p}\leq C\mathcal{E}_{1}^{\frac{p}{%
2}}.  \label{Lp bound}
\end{equation}
\end{lemma}

\begin{proof}
\textit{Step 1: the regularized problem.} Let $g\left( v\right) =\left\vert
v\right\vert ^{r-1}v$ and, for $0<h\leq 1$, let $J_{h}=\left( I+hg\right)
^{-1}$ and $g_{h}=g\circ J_{h}=h^{-1}\left( I-J_{h}\right) $ be the Yosida
approximation of the maximal monotone function $g$ \cite{brezis}. Since $%
g\in C^{1}\left( \mathbb{R}\right) $ is non-decreasing, $J_{h}\in
C^{1}\left( \mathbb{R}\right) $ with $J_{h}^{\prime }=\left( 1+hg^{\prime
}\left( J_{h}\right) \right) ^{-1}$, so that $g_{h}\in C^{1}\left( \mathbb{R}%
\right) $ and, with $s=J_{h}\left( v\right) $,%
\begin{equation*}
0\leq g_{h}^{\prime }\left( v\right) =\frac{g^{\prime }\left( s\right) }{%
1+hg^{\prime }\left( s\right) }\leq \frac{1}{h},\qquad \left\vert
g_{h}\left( v\right) \right\vert \leq \left\vert g\left( v\right)
\right\vert ,\qquad v\in \mathbb{R}.
\end{equation*}%
Moreover, if $v\neq 0$ then $s\neq 0$, $v=s+hg\left( s\right) $ and $g\left(
s\right) ^{2}=\frac{1}{r}g^{\prime }\left( s\right) g\left( s\right) s$, so
that%
\begin{equation}
\frac{g_{h}\left( v\right) ^{2}}{g_{h}^{\prime }\left( v\right) }=\frac{%
g\left( s\right) ^{2}}{g^{\prime }\left( s\right) }+hg\left( s\right) ^{2}=%
\frac{1}{r}g\left( s\right) s+hg\left( s\right) ^{2}\leq g\left( s\right)
s+hg\left( s\right) ^{2}=g_{h}\left( v\right) v.  \label{yosida key}
\end{equation}%
Let $u_{h}$ be the solution of%
\begin{equation*}
\left\{ 
\begin{array}{lc}
\partial _{t}^{2}u_{h}-\Delta u_{h}+a(x)\omega \left( t\right) g_{h}\left(
\partial _{t}u_{h}\right) =0 & \text{in }\mathbb{R}_{+}\times \Omega , \\ 
u_{h}=0 & \text{on }\mathbb{R}_{+}\times \Gamma , \\ 
u_{h}\left( 0,x\right) =u_{0}\quad \text{ and }\quad \partial
_{t}u_{h}\left( 0,x\right) =u_{1}. & 
\end{array}%
\right.
\end{equation*}%
The existence and uniqueness of $u_{h}$ follow from \cite[Theorem 1.1]{lions
straus}, applied on every interval $\left[ 0,T\right] $ with $%
V=H_{0}^{1}\left( \Omega \right) $, $H=W=W\left( t\right) =L^{2}\left(
\Omega \right) $, $a\left( t;u,v\right) =\int_{\Omega }\nabla u\cdot \nabla
v\,dx$ and $b\left( t;u,v\right) =\omega \left( t\right) \int_{\Omega
}a\,g_{h}\left( u\right) v\,dx$. Since $g_{h}$ is $C^{1}$, non-decreasing
and Lipschitz, Hypotheses II(1), II(2), II(4) and IV of \cite{lions straus}
are readily checked, and so is Hypothesis III: a sequence which is bounded
in $L^{\infty }\left( 0,T;H_{0}^{1}\left( \Omega \right) \right) $, with
time derivatives bounded in $L^{\infty }\left( 0,T;L^{2}\left( \Omega
\right) \right) $, has a subsequence which converges strongly in $%
L^{2}\left( \left( 0,T\right) \times K\right) $ for every compact set $K$,
and $g_{h}$ is Lipschitz. For Hypothesis II(3), Young's inequality and $%
\left( \ref{yosida key}\right) $ give%
\begin{equation*}
\begin{array}{l}
\medskip 2\left\vert b^{\prime }\left( t;u,w\right) \right\vert \leq
2\left\vert \omega ^{\prime }\right\vert \dint_{\Omega }a\left\vert
g_{h}\left( u\right) \right\vert \left\vert w\right\vert dx\leq \omega
\dint_{\Omega }ag_{h}^{\prime }\left( u\right) \left\vert w\right\vert
^{2}dx+\left( \frac{\omega ^{\prime }}{\omega }\right) ^{2}\omega
\dint_{\left\{ u\neq 0\right\} }a\frac{g_{h}\left( u\right) ^{2}}{%
g_{h}^{\prime }\left( u\right) }dx \\ 
\leq b_{u}\left( t;u;w,w\right) +\sup_{s\geq 0}\left( \frac{\omega ^{\prime }%
}{\omega }\right) ^{2}b\left( t;u,u\right) .%
\end{array}%
\end{equation*}%
Hence $u_{h}\in W_{loc}^{1,\infty }\left( \mathbb{R}_{+},H_{0}^{1}\left(
\Omega \right) \right) \cap W_{loc}^{2,\infty }\left( \mathbb{R}%
_{+},L^{2}\left( \Omega \right) \right) $ and, since $\Delta u_{h}=\partial
_{t}^{2}u_{h}+a\omega g_{h}\left( \partial _{t}u_{h}\right) \in
L_{loc}^{\infty }\left( \mathbb{R}_{+},L^{2}\left( \Omega \right) \right) $,
also $u_{h}\in L_{loc}^{\infty }\left( \mathbb{R}_{+},H^{2}\left( \Omega
\right) \right) $. Multiplying the equation by $\partial _{t}u_{h}$, we
obtain%
\begin{equation}
E_{u_{h}}\left( t\right) +\dint_{0}^{t}\omega \left( \tau \right)
\dint_{\Omega }a(x)g_{h}\left( \partial _{t}u_{h}\right) \partial
_{t}u_{h}dxd\tau =E_{u}\left( 0\right) ,\quad t\geq 0.  \label{yosida energy}
\end{equation}

\textit{Step 2: estimate for }$w_{h}=\partial _{t}u_{h}$\textit{.} Since $%
g_{h}\in C^{1}\left( \mathbb{R}\right) $ has a bounded derivative and $%
\partial _{t}u_{h}\in W_{loc}^{1,\infty }\left( \mathbb{R}_{+},L^{2}\left(
\Omega \right) \right) $, we have $\omega g_{h}\left( \partial
_{t}u_{h}\right) \in W_{loc}^{1,\infty }\left( \mathbb{R}_{+},L^{2}\left(
\Omega \right) \right) $, with derivative $\omega ^{\prime }g_{h}\left(
\partial _{t}u_{h}\right) +\omega g_{h}^{\prime }\left( \partial
_{t}u_{h}\right) \partial _{t}w_{h}$. Therefore $w_{h}$ is the finite energy
solution of%
\begin{equation*}
\left\{ 
\begin{array}{lc}
\partial _{t}^{2}w_{h}-\Delta w_{h}=-a\omega g_{h}^{\prime }\left( \partial
_{t}u_{h}\right) \partial _{t}w_{h}-a\omega ^{\prime }g_{h}\left( \partial
_{t}u_{h}\right) & \text{in }\mathbb{R}_{+}\times \Omega , \\ 
w_{h}=0 & \text{on }\mathbb{R}_{+}\times \Gamma , \\ 
w_{h}\left( 0\right) =u_{1}\quad \text{ and }\quad \partial _{t}w_{h}\left(
0\right) =\Delta u_{0}-a\omega \left( 0\right) g_{h}\left( u_{1}\right) , & 
\end{array}%
\right.
\end{equation*}%
whose right-hand side%
\begin{equation*}
F_{h}=-a\omega g_{h}^{\prime }\left( \partial _{t}u_{h}\right) \partial
_{t}w_{h}-a\omega ^{\prime }g_{h}\left( \partial _{t}u_{h}\right)
\end{equation*}%
belongs to $L_{loc}^{2}\left( \mathbb{R}_{+},L^{2}\left( \Omega \right)
\right) $, since $g_{h}^{\prime }$ is bounded, $\left\vert g_{h}\left(
v\right) \right\vert \leq h^{-1}\left\vert v\right\vert $, $\omega \in C^{1}$
and $\partial _{t}u_{h},\partial _{t}w_{h}\in L_{loc}^{\infty }\left( 
\mathbb{R}_{+},L^{2}\left( \Omega \right) \right) $. Since moreover $\left(
w_{h}\left( 0\right) ,\partial _{t}w_{h}\left( 0\right) \right) \in
H_{0}^{1}\left( \Omega \right) \times L^{2}\left( \Omega \right) $, $w_{h}$
is the finite energy solution of a linear wave equation with a source term
in $L_{loc}^{2}\left( \mathbb{R}_{+},L^{2}\left( \Omega \right) \right) $,
and therefore satisfies the energy identity (see for instance \cite[Lemma
2.1 and (2.10)]{lions straus})%
\begin{equation*}
E_{w_{h}}\left( t\right) =E_{w_{h}}\left( 0\right)
+\dint_{0}^{t}\dint_{\Omega }F_{h}\partial _{t}w_{h}dxds,\quad t\geq 0.
\end{equation*}%
Using Young's inequality and $g_{h}\left( 0\right) =0$, we get%
\begin{equation*}
\begin{array}{l}
\medskip E_{w_{h}}\left( t\right) +\dint_{0}^{t}\omega \dint_{\Omega
}ag_{h}^{\prime }\left( \partial _{t}u_{h}\right) \left\vert \partial
_{t}w_{h}\right\vert ^{2}dxds=E_{w_{h}}\left( 0\right) -\dint_{0}^{t}\omega
^{\prime }\dint_{\Omega }ag_{h}\left( \partial _{t}u_{h}\right) \partial
_{t}w_{h}dxds \\ 
\leq E_{w_{h}}\left( 0\right) +\dint_{0}^{t}\frac{\omega }{2}\dint_{\Omega
}ag_{h}^{\prime }\left( \partial _{t}u_{h}\right) \left\vert \partial
_{t}w_{h}\right\vert ^{2}dxds+\frac{1}{2}\dint_{0}^{t}\left( \frac{\omega
^{\prime }}{\omega }\right) ^{2}\omega \dint_{\left\{ \partial _{t}u_{h}\neq
0\right\} }a\frac{g_{h}\left( \partial _{t}u_{h}\right) ^{2}}{g_{h}^{\prime
}\left( \partial _{t}u_{h}\right) }dxds.%
\end{array}%
\end{equation*}%
By $\left( \ref{yosida key}\right) $ and $\left( \ref{yosida energy}\right) $%
, we obtain $E_{w_{h}}\left( t\right) \leq E_{w_{h}}\left( 0\right) +\frac{1%
}{2}\sup_{s\geq 0}\left( \omega ^{\prime }/\omega \right) ^{2}E_{u}\left(
0\right) $. Since $\left\vert g_{h}\left( u_{1}\right) \right\vert \leq
\left\vert u_{1}\right\vert ^{r}$, we have $E_{w_{h}}\left( 0\right) \leq 
\frac{1}{2}\left\Vert \nabla u_{1}\right\Vert _{L^{2}}^{2}+\left\Vert \Delta
u_{0}\right\Vert _{L^{2}}^{2}+\left\Vert a\right\Vert _{L^{\infty
}}^{2}\omega \left( 0\right) ^{2}\left\Vert u_{1}\right\Vert _{L^{2r}}^{2r}$%
. Hence%
\begin{equation}
\left\Vert \nabla \partial _{t}u_{h}\right\Vert _{L^{\infty }\left( \mathbb{R%
}_{+},L^{2}\left( \Omega \right) \right) }^{2}+\left\Vert \partial
_{t}^{2}u_{h}\right\Vert _{L^{\infty }\left( \mathbb{R}_{+},L^{2}\left(
\Omega \right) \right) }^{2}\leq C\mathcal{E}_{1},  \label{yosida uniform}
\end{equation}%
where $C$ depends only on $\left\Vert a\right\Vert _{L^{\infty }}$, $\omega
\left( 0\right) $ and $\sup_{t\geq 0}\left\vert \omega ^{\prime }\left(
t\right) /\omega \left( t\right) \right\vert $, and not on $h$.

\textit{Step 3: passage to the limit.} Let $z=u_{h}-u$. For $A,B\in \mathbb{R%
}$, writing $A=J_{h}\left( A\right) +hg_{h}\left( A\right) $ and using the
monotonicity of $g$,%
\begin{equation*}
\begin{array}{l}
\medskip \left( g_{h}\left( A\right) -g\left( B\right) \right) \left(
A-B\right) =\left( g\left( J_{h}\left( A\right) \right) -g\left( B\right)
\right) \left( J_{h}\left( A\right) -B\right) \\ 
\medskip \qquad +hg_{h}\left( A\right) \left( g_{h}\left( A\right) -g\left(
B\right) \right) \geq -\frac{h}{4}\left\vert g\left( B\right) \right\vert
^{2}.%
\end{array}%
\end{equation*}%
Since $z$ solves $\partial _{t}^{2}z-\Delta z=-a\omega \left( g_{h}\left(
\partial _{t}u_{h}\right) -g\left( \partial _{t}u\right) \right) $ with $z=0 
$ on $\Gamma $ and zero initial data, we get, for $t\geq 0$,%
\begin{equation*}
E_{z}\left( t\right) =-\dint_{0}^{t}\omega \dint_{\Omega }a\left(
g_{h}\left( \partial _{t}u_{h}\right) -g\left( \partial _{t}u\right) \right)
\left( \partial _{t}u_{h}-\partial _{t}u\right) dxds\leq \frac{h}{4}%
\left\Vert a\right\Vert _{L^{\infty }}\dint_{0}^{t}\omega \left( s\right)
\left\Vert \partial _{t}u\left( s\right) \right\Vert _{L^{2r}}^{2r}ds,
\end{equation*}%
and the last integral is finite since $\partial _{t}u\in L_{loc}^{\infty
}\left( \mathbb{R}_{+},H_{0}^{1}\left( \Omega \right) \right) \subset
L_{loc}^{\infty }\left( \mathbb{R}_{+},L^{2r}\left( \Omega \right) \right) $
(see \cite[Section 1.5]{lions straus}). Hence $\partial _{t}u_{h}\rightarrow
\partial _{t}u$ in $L^{\infty }\left( 0,T;L^{2}\left( \Omega \right) \right) 
$ for every $T>0$. By $\left( \ref{yosida uniform}\right) $, up to a
subsequence, $\nabla \partial _{t}u_{h}\rightharpoonup \nabla \partial _{t}u$
and $\partial _{t}^{2}u_{h}\rightharpoonup \partial _{t}^{2}u$ weakly-$\ast $
in $L^{\infty }\left( 0,T;L^{2}\left( \Omega \right) \right) $, and the weak-%
$\ast $ lower semicontinuity of the norms gives $\left( \ref{hight energy
inequality}\right) $.

Finally, $\left( \ref{Lp bound}\right) $ follows from the Sobolev embedding $%
H^{1}\left( \Omega \right) \hookrightarrow L^{p}\left( \Omega \right) $ (for 
$d\geq 3$ one only needs $\left\Vert \nabla \partial _{t}u\right\Vert
_{L^{2}}$), together with $\left\Vert \partial _{t}u\right\Vert
_{L^{2}}^{2}\leq 2E_{u}\left( 0\right) $.
\end{proof}

We now prove the finite speed of propagation property. It only uses $a\geq 0$%
, $\omega >0$ and the sign condition $g\left( v\right) v\geq 0$ of the
nonlinearity $g\left( v\right) =\left\vert v\right\vert ^{r-1}v$; neither 
\textbf{(A2)} nor the monotonicity of $\omega $ is needed.

\begin{lemma}
\label{lemma finite speed}Let $u$ be the solution of $\left( \ref{system
intro}\right) $ with initial data $\left( u_{0},u_{1}\right) \in \left(
H^{2}\left( \Omega \right) \cap H_{0}^{1}\left( \Omega \right) \right)
\times H_{0}^{1}\left( \Omega \right) $ and let $R>0$. If $u_{0}=u_{1}=0$
a.e. in $\left\{ x\in \Omega ;~\left\vert x\right\vert >R\right\} $, then,
for every $t\geq 0$,%
\begin{equation*}
u\left( t,x\right) =0\quad \text{for a.e. }x\in \Omega \text{ with }%
\left\vert x\right\vert >R+t.
\end{equation*}
\end{lemma}

\begin{proof}
Fix $T>0$. Let $\psi \in C^{1}\left( \mathbb{R}\right) $ be defined by $\psi
\left( s\right) =0$ for $s\leq 0$ and $\psi \left( s\right) =\frac{s^{2}}{%
1+s^{2}}$ for $s>0$. Then $0\leq \psi \leq 1$, $0\leq \psi ^{\prime }\leq 1$
and $\psi \left( s\right) >0$ for $s>0$. We set%
\begin{equation*}
\chi \left( t,x\right) =\psi \left( \left\vert x\right\vert -R-t\right)
,\qquad F\left( t\right) =\frac{1}{2}\int_{\Omega }\chi \left( t,x\right)
\left( \left\vert \nabla u\left( t,x\right) \right\vert ^{2}+\left\vert
\partial _{t}u\left( t,x\right) \right\vert ^{2}\right) dx,\quad t\in \left[
0,T\right] .
\end{equation*}%
The function $\chi $ is Lipschitz on $\left[ 0,T\right] \times \Omega $, $%
0\leq \chi \leq 1$, and for a.e. $\left( t,x\right) $,%
\begin{equation}
\partial _{t}\chi \left( t,x\right) =-\psi ^{\prime }\left( \left\vert
x\right\vert -R-t\right) ,\qquad \nabla \chi \left( t,x\right) =\psi
^{\prime }\left( \left\vert x\right\vert -R-t\right) \frac{x}{\left\vert
x\right\vert }.  \label{chi derivatives}
\end{equation}

\textit{Step 1: differentiability of }$F$\textit{.} We write $e\left(
t\right) =\frac{1}{2}\left( \left\vert \nabla u\left( t\right) \right\vert
^{2}+\left\vert \partial _{t}u\left( t\right) \right\vert ^{2}\right) $. By
the regularity of $u$ and Lemma \ref{lemma high energy}, $\nabla u$ and $%
\partial _{t}u$ belong to $W^{1,\infty }\left( 0,T;L^{2}\left( \Omega
\right) \right) $, with time derivatives $\nabla \partial _{t}u$ and $%
\partial _{t}^{2}u$. Consequently $e\in W^{1,\infty }\left( 0,T;L^{1}\left(
\Omega \right) \right) $ and, for a.e. $t\in \left( 0,T\right) $, $%
h^{-1}\left( e\left( t+h\right) -e\left( t\right) \right) \rightarrow \nabla
u\cdot \nabla \partial _{t}u+\partial _{t}u\,\partial _{t}^{2}u$ in $%
L^{1}\left( \Omega \right) $ as $h\rightarrow 0$. Writing%
\begin{equation*}
\frac{\chi \left( t+h\right) e\left( t+h\right) -\chi \left( t\right)
e\left( t\right) }{h}=\chi \left( t+h\right) \frac{e\left( t+h\right)
-e\left( t\right) }{h}+\frac{\chi \left( t+h\right) -\chi \left( t\right) }{h%
}e\left( t\right) ,
\end{equation*}%
and using $\left\vert \chi \right\vert \leq 1$, $\left\vert \chi \left(
t+h\right) -\chi \left( t\right) \right\vert \leq \left\vert h\right\vert $,
the pointwise convergence of $\chi \left( t+h\right) $ and of the difference
quotients of $\chi $, and the dominated convergence theorem, we obtain that $%
F$ is Lipschitz on $\left[ 0,T\right] $ and that, for a.e. $t\in \left(
0,T\right) $,%
\begin{equation}
F^{\prime }\left( t\right) =\frac{1}{2}\int_{\Omega }\partial _{t}\chi
\left( \left\vert \nabla u\right\vert ^{2}+\left\vert \partial
_{t}u\right\vert ^{2}\right) dx+\int_{\Omega }\chi \left( \nabla u\cdot
\nabla \partial _{t}u+\partial _{t}u\,\partial _{t}^{2}u\right) dx.
\label{F prime}
\end{equation}

\textit{Step 2: use of the equation.} For a.e. $t\in \left( 0,T\right) $ we
have $u\left( t\right) \in H^{2}\left( \Omega \right) \cap H_{0}^{1}\left(
\Omega \right) $, $\partial _{t}u\left( t\right) \in H_{0}^{1}\left( \Omega
\right) $ and $\partial _{t}^{2}u\left( t\right) =\Delta u\left( t\right)
-a\omega \left( t\right) g\left( \partial _{t}u\left( t\right) \right) $ in $%
L^{2}\left( \Omega \right) $. Since $\chi \left( t,\cdot \right) \in
W^{1,\infty }\left( \Omega \right) $, the function $v=\chi \left( t\right)
\partial _{t}u\left( t\right) $ belongs to $H_{0}^{1}\left( \Omega \right) $%
, with $\nabla v=\chi \nabla \partial _{t}u+\partial _{t}u\nabla \chi $.
Since $\Delta u\left( t\right) \in L^{2}\left( \Omega \right) $, Green's
formula $\int_{\Omega }v\Delta u\,dx=-\int_{\Omega }\nabla v\cdot \nabla
u\,dx$ holds for $v\in H_{0}^{1}\left( \Omega \right) $ (by density of $%
C_{0}^{\infty }\left( \Omega \right) $ in $H_{0}^{1}\left( \Omega \right) $%
), and no boundary term appears on $\Gamma $. Hence%
\begin{equation*}
\int_{\Omega }\chi \partial _{t}u\,\partial _{t}^{2}u\,dx=-\int_{\Omega
}\chi \nabla \partial _{t}u\cdot \nabla u\,dx-\int_{\Omega }\partial
_{t}u\nabla \chi \cdot \nabla u\,dx-\omega \left( t\right) \int_{\Omega
}a\chi \left\vert \partial _{t}u\right\vert ^{r+1}dx.
\end{equation*}%
Plugging this into $\left( \ref{F prime}\right) $ and using $\left( \ref{chi
derivatives}\right) $, we get, for a.e. $t\in \left( 0,T\right) $,%
\begin{equation*}
F^{\prime }\left( t\right) =-\int_{\Omega }\psi ^{\prime }\left( \left\vert
x\right\vert -R-t\right) \left( \frac{\left\vert \nabla u\right\vert
^{2}+\left\vert \partial _{t}u\right\vert ^{2}}{2}+\partial _{t}u\frac{x}{%
\left\vert x\right\vert }\cdot \nabla u\right) dx-\omega \left( t\right)
\int_{\Omega }a\chi \left\vert \partial _{t}u\right\vert ^{r+1}dx.
\end{equation*}%
Since $\left\vert \partial _{t}u\frac{x}{\left\vert x\right\vert }\cdot
\nabla u\right\vert \leq \left\vert \partial _{t}u\right\vert \left\vert
\nabla u\right\vert \leq \frac{1}{2}\left( \left\vert \nabla u\right\vert
^{2}+\left\vert \partial _{t}u\right\vert ^{2}\right) $, $\psi ^{\prime
}\geq 0$, $a\geq 0$, $\chi \geq 0$ and $\omega >0$, we deduce that $%
F^{\prime }\left( t\right) \leq 0$ for a.e. $t\in \left( 0,T\right) $.

\textit{Step 3: conclusion.} Since $\chi \left( 0,x\right) =\psi \left(
\left\vert x\right\vert -R\right) =0$ for $\left\vert x\right\vert \leq R$,
and $\nabla u_{0}=0$, $u_{1}=0$ a.e. in $\left\{ \left\vert x\right\vert
>R\right\} $ (recall that $\nabla w=0$ a.e. on $\left\{ w=0\right\} $ for $%
w\in H^{1}$), we have $F\left( 0\right) =0$. As $F$ is Lipschitz, $F\left(
t\right) =F\left( 0\right) +\int_{0}^{t}F^{\prime }\leq 0$, and since $F\geq
0$, we obtain $F\left( t\right) =0$ for all $t\in \left[ 0,T\right] $.
Because $\chi \left( t,x\right) >0$ for $\left\vert x\right\vert >R+t$, this
gives%
\begin{equation}
\nabla u\left( t,x\right) =0\quad \text{and}\quad \partial _{t}u\left(
t,x\right) =0\quad \text{for a.e. }x\in \Omega \text{ with }\left\vert
x\right\vert >R+t,\quad t\in \left[ 0,T\right] .  \label{fsp derivatives}
\end{equation}%
Finally, since $u\in W^{1,\infty }\left( 0,T;L^{2}\left( \Omega \right)
\right) $, we have $u\left( t\right) =u_{0}+\int_{0}^{t}\partial _{t}u\left(
s\right) ds$ in $L^{2}\left( \Omega \right) $, hence, by Fubini's theorem, $%
u\left( t,x\right) =u_{0}\left( x\right) +\int_{0}^{t}\partial _{t}u\left(
s,x\right) ds$ for a.e. $x\in \Omega $. If $\left\vert x\right\vert >R+t$,
then $\left\vert x\right\vert >R+s$ for all $s\in \left[ 0,t\right] $; by $%
\left( \ref{fsp derivatives}\right) $ and Fubini's theorem, $\partial
_{t}u=0 $ a.e. on $\left\{ \left( s,x\right) ;~0<s<t,~\left\vert
x\right\vert >R+t\right\} $. Since also $u_{0}=0$ a.e. on $\left\{
\left\vert x\right\vert >R\right\} $, we conclude that $u\left( t,x\right) =0
$ for a.e. $x$ with $\left\vert x\right\vert >R+t$. As $T>0$ is arbitrary,
the proof is complete.
\end{proof}

\begin{corollary}
\label{corollary support}Let $\left( u_{0},u_{1}\right) \in \left(
H^{2}\left( \Omega \right) \cap H_{0}^{1}\left( \Omega \right) \right)
\times H_{0}^{1}\left( \Omega \right) $ have support contained in $B_{R_{1}}$%
. Then, for every $t\geq 0$, the support of $u\left( t\right) $ is contained
in $B_{R_{1}+t}$. In particular, $\left\vert \Omega \cap \func{supp}u\left(
t\right) \right\vert \leq \left\vert B_{1}\right\vert \left( R_{1}+t\right)
^{d}$.
\end{corollary}

\begin{proof}
The support of $\left( u_{0},u_{1}\right) $ is a closed and bounded set
contained in the open ball $B_{R_{1}}$, hence it is contained in $\overline{%
B_{R}}$ for some $R<R_{1}$. By Lemma \ref{lemma finite speed}, $u\left(
t\right) =0$ a.e. in $\left\{ \left\vert x\right\vert >R+t\right\} $, so
that $\func{supp}u\left( t\right) \subset \overline{B_{R+t}}\subset
B_{R_{1}+t}$.
\end{proof}

The study of the behavior of the energy of solutions of damped wave
equations has a long history. We first recall the results for linear damping
($r=1$, $\omega \equiv 1$). If $a\left( x\right) \geq \epsilon _{0}>0$ near
infinity (together with a geometric condition on the damped region), then $%
E_{u}\left( t\right) \leq C\left( 1+t\right) ^{-1}$ for data in $H^{1}\times
L^{2}$; this was proved in \cite{nakao} when $a$ is also positive near a
part of the boundary (Lions' condition) and, under the geometric control
condition of \cite{blr}, for data in $H_{0}^{1}\left( \Omega \right) \times
L^{2}\left( \Omega \right) $, in \cite{Daou linear}. For weighted initial
data, Ikehata and Matsuyama \cite{ike-matsu} obtained the faster estimate $%
E_{u}\left( t\right) \leq C\left( 1+t\right) ^{-2}$ when $a\left( x\right)
=1 $. Ikehata \cite{ikehata} proved the same rate when $a\left( x\right)
\geq \epsilon _{0}>0$ near infinity and the obstacle $O=\mathbb{R}%
^{d}\backslash \Omega $ is star-shaped with respect to the origin, and the
same rate was obtained in \cite{Daou linear} for exterior domains, $d\geq 2$%
, under the (GCC) condition and $a\left( x\right) \geq \epsilon _{0}>0$ near
infinity, for initial data such that $\left\Vert \mathfrak{d}\left( \cdot
\right) \left( u_{1}+au_{0}\right) \right\Vert _{L^{2}}<\infty $, where $%
\mathfrak{d}\left( x\right) =\left\vert x\right\vert $ if $d\geq 3$ and $%
\mathfrak{d}\left( x\right) =\left\vert x\right\vert \ln \left( B\left\vert
x\right\vert \right) $ if $d=2$. In \cite{AIK}, Aloui, Ibrahim and Khenissi
showed that $E_{u}\left( t\right) \leq C\left( 1+t\right) ^{-\min \left( 1+%
\frac{d}{2},\frac{3d}{4}\right) }$ for compactly supported initial data
under (GCC) and $a\left( x\right) =1$ near infinity.

For the Klein--Gordon equation with a localized nonlinear damping, Nakao 
\cite{nakao klein} proved, for compactly supported data, 
\begin{equation}
E_{u}\left( t\right) \leq \left\{ 
\begin{array}{ll}
C\left( 1+t\right) ^{-\frac{2+d-dr}{r-1}}, & \text{if }1<r<1+\frac{2}{d}, \\ 
C\left( \ln \left( 2+t\right) \right) ^{-d}, & \text{if }r=1+\frac{2}{d}.%
\end{array}%
\right.  \label{log nakao}
\end{equation}%
Mochizuki and Motai \cite{MM} considered the Klein--Gordon equation in $%
\mathbb{R}^{d}$ with a globally distributed damping $b\left( x,t\right)
\left\vert \partial _{t}u\right\vert ^{r-1}\partial _{t}u$, where $b$ is
bounded and $\left\vert \partial _{t}b\right\vert +\left\vert \nabla
b\right\vert \leq Cb$. When $b\geq b_{1}>0$, they showed, for weighted
initial data and $1<r<1+\frac{2}{d},$ 
\begin{equation}
E_{u}\left( t\right) \leq C\left( 1+t\right) ^{-\gamma },\quad 0<\gamma <%
\frac{2+d-dr}{r-1},\ \gamma \leq 1.  \label{motai klein}
\end{equation}%
More generally, if $b\left( x,t\right) \geq b_{1}\left( 1+\left\vert
x\right\vert +t\right) ^{-\delta }$ with $0\leq \delta <1$, the same holds
for $1<r<1+\frac{2\left( 1-\delta \right) }{d}$ and $0<\gamma <\frac{2\left(
1-\delta \right) }{r-1}-d$, $\gamma \leq 1$. For other results on the decay
of the total energy we refer to \cite{ikehata
1,kawa,Racke,nakao-ba,ono,ikehata2} and the references therein.

For wave equations with a superlinear damping term, progress towards sharp
estimates of $E_{u}(t)$ has been slow, and the problem is known to be
difficult. For the wave equation in $\mathbb{R}^{d}$ with a globally
distributed damping $b\left( x,t\right) \left\vert \partial _{t}u\right\vert
^{r-1}\partial _{t}u$, where $b$ is non-increasing in $t$ and $b_{1}\left(
1+\left\vert x\right\vert +t\right) ^{-\delta }\leq b\left( x,t\right) \leq
b_{2}$ with $0\leq \delta <1$, Mochizuki and Motai \cite{MM} obtained a
logarithmic decay rate for $1<r\leq 1+\frac{2\left( 1-\delta \right) }{d}$
and weighted initial data. They also showed that, when $d\geq 2$, $0\leq
b\left( x,t\right) \leq b_{3}\left( 1+\left\vert x\right\vert \right)
^{-\delta }$ and $r>1+\frac{2\left( 1-\delta \right) }{d-1}$, the energy
does not tend to zero for a class of small initial data. Todorova and
Yordanov \cite{todo yord} proved that, for compactly supported data and $%
d\geq 3,$ the energy decays polynomially, $E_{u}\left( t\right) \leq C\left(
1+t\right) ^{-\gamma }$ for some $\gamma >0,$ if $1<r\leq 1+\frac{1}{d+1}$.
Wakasa and Yordanov \cite{W yordanov} studied the one-dimensional case with
globally distributed damping and obtained a polynomial decay rate (with
exponent less than $\frac{1}{2}$) for compactly supported data. In \cite%
{daou nonlinea}, for compactly supported smooth data and $\omega \equiv 1$,
it is shown that 
\begin{equation*}
E_{u}\left( t\right) \leq C\left( 1+t\right) ^{-\gamma },\quad 0<\gamma
<\min \left( \frac{2r}{r+3},\frac{d+2-dr}{r-1},\frac{p-2r}{r-1}\right) ,
\end{equation*}%
where $p=\frac{2d}{d-2}$ if $d\geq 3$ and $p=2\left( r+1\right) $ if $d\leq
2 $, and for a class of weighted smooth data 
\begin{equation*}
E_{u}\left( t\right) \leq C\left( 1+t\right) ^{-\gamma },\quad 0<\gamma
<\min \left( \frac{r}{r+2},\frac{d+2-dr}{r-1},\frac{p-2r}{r-1}\right) .
\end{equation*}

Damping coefficients which depend on time arise naturally in applications:
in mechanical systems, the friction properties of a medium may change in
time (for instance through wear or ageing of the damping material), and in
feedback stabilization the gain of the feedback law may be tuned in time,
either decreasing (to save control energy) or increasing (to accelerate the
dissipation). From the mathematical point of view, wave equations with a
time dependent damping $b\left( t\right) \partial _{t}u$ have been studied
extensively. For linear damping, Wirth \cite{wirth1,wirth2} described how
the behaviour of the coefficient $b$ determines the asymptotic behaviour of
the solutions (non-effective and effective dissipation); see also the
references therein. Two degenerate situations should be kept in mind. If $%
b\in L^{1}\left( 0,\infty \right) $, the dissipation is too weak: since $%
E^{\prime }\left( t\right) \geq -2b\left( t\right) E\left( t\right) $, the
energy stays bounded from below by $e^{-2\int_{0}^{\infty }b}E\left(
0\right) $. If $1/b\in L^{1}\left( 0,\infty \right) $, the damping is too
strong: formally $\partial _{t}u\approx b^{-1}\Delta u$, so that the
solution behaves like a heat flow run for the finite time $\int_{0}^{\infty
}b^{-1}$ (overdamping). For semilinear wave equations with time dependent
damping we refer to Nishihara \cite{nishihara tokyo} and Lin, Nishihara and
Zhai \cite{LNZ}, and for dissipative wave systems with time dependent
nonlinear damping forces to Pucci and Serrin \cite{pucci serrin}. In bounded
domains, decay rates for wave equations with nonlinear, possibly time
dependent, damping are usually derived from integral inequalities in the
spirit of Martinez \cite{martinez}; see also \cite{daou dcds} and the
references therein. In exterior domains the local energy has to be compared
with the volume of the support of the solution, and we use instead weighted
multipliers combined with a weighted observability estimate. Note that, as
in the linear case, our assumption $\int_{0}^{\infty }\rho =\infty $
excludes both degenerate regimes: weak dissipation ($\int_{0}^{\infty
}\omega <\infty $) when $\omega $ is non-increasing, and overdamping ($%
\int_{0}^{\infty }\omega ^{-1}<\infty $) when $\omega $ is non-decreasing.

In this paper we extend the first estimate of \cite{daou nonlinea} recalled
above to the time dependent damping $a(x)\omega (t)\left\vert \partial
_{t}u\right\vert ^{r-1}\partial _{t}u$. The decay is expressed in terms of
the accumulated weight $\Lambda \left( t\right) =1+\int_{0}^{t}\rho \left(
s\right) ds$. Note that the problem cannot be reduced to the case $\omega
\equiv 1$ by a change of the time variable, since such a change introduces a
time dependent propagation speed. Our main contributions are the following.

\begin{enumerate}
\item Theorem \ref{main theorem} gives a decay rate for every monotone
coefficient $\omega $, non-increasing or non-decreasing and possibly
unbounded. The admissible exponents are described by two integrability
conditions, $J_{1}\left( \gamma \right) <\infty $ and $J_{2}\left( \gamma
\right) <\infty $, which make explicit the interplay between $\omega $, the
accumulated weight $\Lambda $ and the volume of the support of the solution.
The condition $J_{2}\left( \gamma \right) <\infty $ is a genuine restriction
on the growth of $\omega $: for $\omega \left( t\right) =\left( 1+t\right)
^{\alpha }$ with $\alpha $ close to $1$, assumption \textbf{(A3)} holds but $%
J_{2}\left( \gamma \right) =\infty $ for every $\gamma >0$ (see the
discussion after Corollary \ref{corollary model increasing}).

\item The proof requires all the multiplier estimates of \cite{daou nonlinea}
to be redone with respect to the time dependent dissipation $\omega \left(
t\right) \int_{\Omega }a\left\vert \partial _{t}u\right\vert ^{r+1}dx$. The
weights now depend on $\rho $ and $\omega $, and the structural condition $%
\left( \omega \rho ^{r}\right) ^{\prime }\leq 0$ explains the choice $\rho
=\omega $ or $\rho =\omega ^{-1}$.

\item For $\omega \left( t\right) =\left( 1+t\right) ^{\alpha }$ the
admissible range of $\left( r,\gamma \right) $ depends on $\alpha $
(Corollaries \ref{corollary model} and \ref{corollary model increasing}): a
decaying coefficient shrinks the range of $r$ to $r<1+\frac{2\left( 1+\alpha
\right) }{d}$, while a growing coefficient enlarges one of the constraints
and tightens the other.

\item The result also holds in dimension $d=1$, on a half-line or on the complement of a compact interval, where
assumption \textbf{(A2)} is automatic. This complements the one-dimensional
result of \cite{W yordanov} for a globally distributed damping on the whole
line.

\item Proposition \ref{proposition nondecay} shows that the assumption $%
\int_{0}^{\infty }\omega =\infty $ is necessary when $\omega $ is
non-increasing.
\end{enumerate}

We set%
\begin{equation}
p=\left\{ 
\begin{array}{ll}
\text{a fixed number in }\left( 2r,\infty \right) & \text{if }d\leq 2, \\ 
\frac{2d}{d-2} & \text{if }d\geq 3,%
\end{array}%
\right.  \label{p definition}
\end{equation}%
$q=\frac{p-2r}{r-1}$ and, for $\gamma >0,$%
\begin{equation}
J_{1}\left( \gamma \right) =\dint_{0}^{\infty }\left( \omega \left( s\right)
\right) ^{-\frac{2}{r-1}}\left( \rho \left( s\right) \right) ^{\frac{r+1}{r-1%
}}\left( 1+s\right) ^{d}\left( \Lambda \left( s\right) \right) ^{\gamma -1-%
\frac{2}{r-1}}ds,  \label{J gamma}
\end{equation}%
\begin{equation}
J_{2}\left( \gamma \right) =\dint_{0}^{\infty }\left( \omega \left( s\right)
\right) ^{\frac{p-2}{r-1}}\left( \rho \left( s\right) \right) ^{\frac{p-r-1}{%
r-1}}\left( \Lambda \left( s\right) \right) ^{\gamma -1-q}ds.
\label{J2 gamma}
\end{equation}%
If $\omega $ is bounded (in particular if $\omega $ is non-increasing), then 
$\omega ^{\frac{p-2}{r-1}}\rho ^{\frac{p-r-1}{r-1}}\leq C\rho $ and $%
\int_{0}^{\infty }\rho \Lambda ^{\gamma -1-q}ds<\infty $ for $\gamma <q$, so
that $J_{2}\left( \gamma \right) <\infty $ whenever $\gamma <q$. If $\omega $
is non-decreasing, then $\omega ^{\frac{p-2}{r-1}}\rho ^{\frac{p-r-1}{r-1}%
}=\omega $ and $J_{2}\left( \gamma \right) =\int_{0}^{\infty }\omega \left(
s\right) \left( \Lambda \left( s\right) \right) ^{\gamma -1-q}ds$. In this
case, if $\omega $ is unbounded, $J_{2}\left( \gamma \right) <\infty $
restricts the growth of $\omega $. This restriction comes from the estimate
of the source term $f=-a\omega \left\vert \partial _{t}u\right\vert
^{r-1}\partial _{t}u$, for which we only use the bound $\left( \ref{Lp bound}%
\right) $, which does not decay in time. When $d\leq 2$, $p$ can be chosen
arbitrarily large, so that for bounded $\omega $ the constraint $\gamma <q$
can be made void, at the cost of the constant $C$ and of the power $\mathcal{%
E}_{1}^{\frac{p}{2}}$ in $\left( \ref{energy decay rate 3}\right) $.

\begin{theorem}
\label{main theorem}Assume \textbf{(A1)}, \textbf{(A2)} and \textbf{(A3)}.
Let $\gamma $ be such that%
\begin{equation}
0<\gamma <\frac{2r}{r+3},\quad J_{1}\left( \gamma \right) <\infty \quad 
\text{and}\quad J_{2}\left( \gamma \right) <\infty .  \label{gamma condition}
\end{equation}%
Let $\left( u_{0},u_{1}\right) \in \left( H^{2}\left( \Omega \right) \cap
H_{0}^{1}\left( \Omega \right) \right) \times H_{0}^{1}\left( \Omega \right) 
$ have support contained in $B_{R_{1}}.$ Then the solution $u$ of the system 
$\left( \ref{system intro}\right) $ satisfies, for all $t\geq 0,$%
\begin{equation}
E_{u}\left( t\right) \leq C\left( 1+\int_{0}^{t}\rho \left( s\right)
ds\right) ^{-\gamma }\left( E_{u}\left( 0\right) +\left\Vert
u_{0}\right\Vert _{L^{2}}^{2}+\left\Vert u_{0}\right\Vert
_{L^{r+1}}^{r+1}+\left( 1+R_{1}\right) ^{d}+\mathcal{E}_{1}^{\frac{p}{2}%
}\right) ,  \label{energy decay rate 3}
\end{equation}%
where $\mathcal{E}_{1}$ is given by $\left( \ref{E1}\right) $ and $C>0$ is a
constant which depends on $d,r,\gamma ,p,\Omega ,a$ and $\omega $ (in
particular on $\rho \left( 0\right) $, $\rho ^{\prime }\left( 0\right) $, $M$%
, $\omega \left( 0\right) $ and $\sup_{t\geq 0}\left\vert \omega ^{\prime
}/\omega \right\vert $), but neither on $R_{1}$ nor on the initial data.
\end{theorem}

\begin{remark}
\label{remark cases}

\begin{enumerate}
\item \textbf{Non-decreasing and bounded }$\omega $. Then $\omega $ and $%
\rho =\omega ^{-1}$ are bounded from above and from below by positive
constants, $\Lambda \left( t\right) $ is comparable to $1+t$, $J_{2}\left(
\gamma \right) <\infty $ if and only if $\gamma <\frac{p-2r}{r-1}$, and $%
J_{1}\left( \gamma \right) <\infty $ if and only if $\gamma <\frac{d+2-dr}{%
r-1}$. Hence $\left( \ref{energy decay rate 3}\right) $ gives $E_{u}\left(
t\right) \leq C\left( 1+t\right) ^{-\gamma }$ for every $0<\gamma <\min
\left( \frac{2r}{r+3},\frac{d+2-dr}{r-1},\frac{p-2r}{r-1}\right) $, which is
the rate of \cite{daou nonlinea} (when $d\leq 2$, with the choice $p=2\left(
r+1\right) $).

\item \textbf{Non-decreasing and unbounded }$\omega $. The only place where
the size of $\omega $ enters is the estimate of the source term $f=-a\omega
\left\vert \partial _{t}u\right\vert ^{r-1}\partial _{t}u$ in the
observability inequality, whose $L^{2}$ norm grows like $\omega $. This is
measured by $J_{2}\left( \gamma \right) =\int_{0}^{\infty }\omega \Lambda
^{\gamma -1-q}ds$. In return, a large $\omega $ improves $J_{1}\left( \gamma
\right) $, whose integrand contains $\omega ^{-\frac{r+3}{r-1}}$ (see
Corollary \ref{corollary model increasing}).

\item \textbf{Non-increasing }$\omega $. Then $\rho =\omega $ and the
integrand in $\left( \ref{J gamma}\right) $ is $\omega \left( s\right)
\left( 1+s\right) ^{d}\left( \Lambda \left( s\right) \right) ^{\gamma -1-%
\frac{2}{r-1}}$. The factor $\left( 1+s\right) ^{d}$ comes from the volume
of the support of $u\left( s\right) $, while $\Lambda \left( s\right) $
grows more slowly than $1+s$ when $\omega $ decays; this is why the
condition $J_{1}\left( \gamma \right) <\infty $ is more restrictive than $%
\gamma <\frac{d+2-dr}{r-1}$ in this case (see Corollary \ref{corollary model}%
).

\item To prove this result, we employ the same ideas as in \cite{daou
nonlinea} . The main changes are the choice of the weights (which now depend
on $\rho $ and $\omega $) and the fact that all the Young inequalities have
to be performed with respect to the time dependent dissipation $\omega
\left( t\right) \int_{\Omega }a\left\vert \partial _{t}u\right\vert ^{r+1}dx$%
.

\item \textbf{The constant term }$\left( 1+R_{1}\right) ^{d}$. The term $%
\left( 1+R_{1}\right) ^{d}$ in $\left( \ref{energy decay rate 3}\right) $
does not depend on the size of the data. It comes from Lemma \ref{Lemma
estimate 2 and 2r}: where $\left\vert \partial _{t}u\right\vert $ is small,
the quadratic quantity $a\left\vert \partial _{t}u\right\vert ^{2}$ cannot
be controlled by the nonlinear dissipation $\omega a\left\vert \partial
_{t}u\right\vert ^{r+1}$, and Young's inequality produces a term
proportional to the volume of the support of $u\left( s\right) $, which is
contained in $B_{R_{1}+s}$. The same phenomenon occurs for $\omega \equiv 1$
in \cite{daou nonlinea}. Of course, $\left( \ref{energy decay rate 3}\right) 
$ may be combined with $E_{u}\left( t\right) \leq E_{u}\left( 0\right) $.
Moreover, since the right-hand side of $\left( \ref{energy decay rate 3}%
\right) $ involves $\mathcal{E}_{1}$, the estimate cannot be extended by
density to finite energy data. Whether a decay rate holds for compactly
supported data in $H_{0}^{1}\left( \Omega \right) \times L^{2}\left( \Omega
\right) $ remains open.

\item \textbf{Optimality.} The restriction $\gamma <\frac{2r}{r+3}$ comes
from the construction of the Lyapunov functional (it is equivalent to $\mu
>0 $ in $\left( \ref{mu}\right) $), and the restriction $r<1+\frac{2\left(
1+\alpha \right) }{d}$ in Corollary \ref{corollary model} comes from the
condition $J_{1}\left( \gamma \right) <\infty $. This condition plays the
same role as the integrability condition (3.12) in \cite{MM}, and, with $%
\delta =-\alpha $, the restriction $r<1+\frac{2\left( 1-\delta \right) }{d}$
coincides with the threshold of the decay results of Mochizuki and Motai 
\cite{MM} for a globally distributed damping $b\left( x,t\right) \geq
b_{1}\left( 1+\left\vert x\right\vert +t\right) ^{-\delta }$ in $\mathbb{R}%
^{d}$. We do not know whether these restrictions are necessary; the
optimality of our result remains an open question.
\end{enumerate}
\end{remark}

For the model case $\omega (t)=(1+t)^{\alpha }$, $-1<\alpha \leq 0$, we have 
$\rho =\omega $, $\rho \rho ^{\prime \prime }-\left( \rho ^{\prime }\right)
^{2}=-\alpha \left( 1+t\right) ^{2\alpha -2}\geq 0$, $\left\vert \rho
^{\prime \prime }\right\vert \leq \left( 1-\alpha \right) \left\vert \rho
^{\prime }\right\vert $ and $\Lambda \left( t\right) $ is comparable to $%
\left( 1+t\right) ^{1+\alpha }$. A direct computation shows that $%
J_{1}\left( \gamma \right) <\infty $ if and only if $\gamma <\frac{2}{r-1}-%
\frac{d}{1+\alpha }$. Thus Theorem \ref{main theorem} gives:

\begin{corollary}
\label{corollary model}Assume \textbf{(A1)}, \textbf{(A2)}, $\omega \left(
t\right) =\left( 1+t\right) ^{\alpha }$ with $-1<\alpha \leq 0$ and $1<r<1+%
\frac{2\left( 1+\alpha \right) }{d}$. Let $\left( u_{0},u_{1}\right) $ be as
in Theorem \ref{main theorem}. Then%
\begin{equation*}
E_{u}\left( t\right) \leq C\left( 1+t\right) ^{-\left( 1+\alpha \right)
\gamma }\left( E_{u}\left( 0\right) +\left\Vert u_{0}\right\Vert
_{L^{2}}^{2}+\left\Vert u_{0}\right\Vert _{L^{r+1}}^{r+1}+\left(
1+R_{1}\right) ^{d}+\mathcal{E}_{1}^{\frac{p}{2}}\right) ,
\end{equation*}%
for every $0<\gamma <\min \left( \frac{2r}{r+3},\frac{p-2r}{r-1},\frac{2}{r-1%
}-\frac{d}{1+\alpha }\right) .$
\end{corollary}

For $\omega (t)=(1+t)^{\alpha }$ with $0<\alpha <1$, we have $\rho =\left(
1+t\right) ^{-\alpha }$, $\rho \rho ^{\prime \prime }-\left( \rho ^{\prime
}\right) ^{2}=\alpha \left( 1+t\right) ^{-2\alpha -2}\geq 0$, $\left\vert
\rho ^{\prime \prime }\right\vert \leq \left( 1+\alpha \right) \left\vert
\rho ^{\prime }\right\vert $, $\omega ^{\prime }/\omega $ is bounded and $%
\Lambda \left( t\right) $ is comparable to $\left( 1+t\right) ^{1-\alpha }$.
A direct computation shows that $J_{1}\left( \gamma \right) <\infty $ if and
only if $\gamma <\frac{d+2-dr+2\alpha }{\left( 1-\alpha \right) \left(
r-1\right) }$, and $J_{2}\left( \gamma \right) <\infty $ if and only if $%
\gamma <q-\frac{2\alpha }{1-\alpha }$. Thus Theorem \ref{main theorem} gives:

\begin{corollary}
\label{corollary model increasing}Assume \textbf{(A1)}, \textbf{(A2)} and $%
\omega \left( t\right) =\left( 1+t\right) ^{\alpha }$ with $0<\alpha <\frac{q%
}{q+2}$, where $q=\frac{p-2r}{r-1}$. Let $\left( u_{0},u_{1}\right) $ be as
in Theorem \ref{main theorem}. Then%
\begin{equation*}
E_{u}\left( t\right) \leq C\left( 1+t\right) ^{-\left( 1-\alpha \right)
\gamma }\left( E_{u}\left( 0\right) +\left\Vert u_{0}\right\Vert
_{L^{2}}^{2}+\left\Vert u_{0}\right\Vert _{L^{r+1}}^{r+1}+\left(
1+R_{1}\right) ^{d}+\mathcal{E}_{1}^{\frac{p}{2}}\right) ,
\end{equation*}%
for every $0<\gamma <\min \left( \frac{2r}{r+3},\frac{d+2-dr+2\alpha }{%
\left( 1-\alpha \right) \left( r-1\right) },q-\frac{2\alpha }{1-\alpha }%
\right) .$
\end{corollary}

The restriction $\alpha <1$ is natural: for $\alpha >1$ we have $%
\int_{0}^{\infty }\omega ^{-1}ds<\infty $ (overdamping), and \textbf{(A3)}
fails. For $\alpha =1$, \textbf{(A3)} holds, but $\Lambda \left( t\right) $
grows like $\log \left( 2+t\right) $ and $J_{2}\left( \gamma \right) =\infty 
$ for every $\gamma >0$. More generally, for $\frac{q}{q+2}\leq \alpha \leq
1 $ we have $J_{2}\left( \gamma \right) =\infty $ for every $\gamma >0$, and
Theorem \ref{main theorem} gives no decay rate.

In terms of the time variable, Corollaries \ref{corollary model} and \ref%
{corollary model increasing} give the decay exponents $\left( 1+\alpha
\right) \gamma $ and $\left( 1-\alpha \right) \gamma $ respectively. Since $%
\gamma <\frac{2r}{r+3}$ in both cases, the rate guaranteed for a growing
coefficient can be slower than for $\omega \equiv 1$, although the
constraint coming from $J_{1}$ is relaxed. This is consistent with the
overdamping heuristic recalled in the introduction: a large damping
coefficient slows down the effective (heat-like) evolution. We do not know
whether this loss is sharp or an artefact of the method.

Finally, in the proof of Theorem \ref{main theorem} the assumption $r<1+%
\frac{2}{d}$ is used only through $2r<p$ (in $\left( \ref{E1}\right) $ and
Lemma \ref{Lemma estimate 2 and 2r}) and through $\gamma <1$. For bounded or
decaying $\omega $, the condition $J_{1}\left( \gamma \right) <\infty $
forces $r<1+\frac{2}{d}$ anyway, but for $\omega \left( t\right) =\left(
1+t\right) ^{\alpha }$ with $\alpha >0$ it only requires $r<1+\frac{2\left(
1+\alpha \right) }{d}$. We therefore expect Corollary \ref{corollary model
increasing} to extend to $1+\frac{2}{d}\leq r<1+\frac{2\left( 1+\alpha
\right) }{d}$, under $2r<p$ and $\gamma <\min \left( 1,\frac{2r}{r+3}\right) 
$; we do not pursue this here.

The next result shows that, when $\omega $ is non-increasing, the condition $%
\int_{0}^{\infty }\rho =\int_{0}^{\infty }\omega =\infty $ in \textbf{(A3)}
cannot be removed.

\begin{proposition}
\label{proposition nondecay}Assume that $a\in L^{\infty }\left( \Omega
\right) $ is non-negative, that $\omega \in C^{1}\left( [0,\infty )\right) $
is positive with $\omega ^{\prime }/\omega $ bounded, and that $%
\int_{0}^{\infty }\omega \left( s\right) ds<\infty $. Let $\left(
v_{0},v_{1}\right) \in \left( H^{2}\left( \Omega \right) \cap
H_{0}^{1}\left( \Omega \right) \right) \times H_{0}^{1}\left( \Omega \right) 
$, $\left( v_{0},v_{1}\right) \neq \left( 0,0\right) $, and for $\ell >0$
let $u_{\ell }$ be the solution of $\left( \ref{system intro}\right) $ with
initial data $\ell \left( v_{0},v_{1}\right) $. Then there exists $\ell
_{0}>0$ such that%
\begin{equation*}
E_{u_{\ell }}\left( t\right) \geq \frac{1}{2}E_{u_{\ell }}\left( 0\right)
>0,\quad \text{for all }t\geq 0\text{ and }0<\ell \leq \ell _{0}.
\end{equation*}
\end{proposition}

\begin{proof}
Let $0<\ell \leq 1$ and $u=u_{\ell }$. Since $2<r+1<p$, the Sobolev
embedding gives $\left\Vert \partial _{t}u\right\Vert _{L^{r+1}}\leq
C\left\Vert \partial _{t}u\right\Vert _{H^{1}}$, and by Lemma \ref{lemma
high energy} and $\left( \ref{energy estimate intro}\right) $, $\left\Vert
\partial _{t}u\left( t\right) \right\Vert _{H^{1}}^{2}\leq C\mathcal{E}_{1}$
for all $t\geq 0$ (Lemma \ref{lemma high energy} only uses $\omega \left(
0\right) $ and the bound on $\omega ^{\prime }/\omega $). For the data $\ell
\left( v_{0},v_{1}\right) $ we have $\mathcal{E}_{1}\leq \ell ^{2}C_{v}$,
where $C_{v}$ depends only on $\left( v_{0},v_{1}\right) $. Hence, by $%
\left( \ref{energy estimate intro}\right) ,$%
\begin{equation*}
\begin{array}{l}
\medskip E_{u}\left( t\right) \geq E_{u}\left( 0\right) -\left\Vert
a\right\Vert _{L^{\infty }}\dint_{0}^{\infty }\omega \left( s\right)
\left\Vert \partial _{t}u\left( s\right) \right\Vert _{L^{r+1}}^{r+1}ds\geq
E_{u}\left( 0\right) -C\mathcal{E}_{1}^{\frac{r+1}{2}}\dint_{0}^{\infty
}\omega \left( s\right) ds \\ 
\geq \ell ^{2}E_{v}\left( 0\right) -C\ell ^{r+1}\dint_{0}^{\infty }\omega
\left( s\right) ds,%
\end{array}%
\end{equation*}%
where $E_{v}\left( 0\right) =\frac{1}{2}\left( \left\Vert \nabla
v_{0}\right\Vert _{L^{2}}^{2}+\left\Vert v_{1}\right\Vert
_{L^{2}}^{2}\right) >0$. Since $r+1>2$, the result follows by choosing $\ell
_{0}\leq 1$ such that $C\ell _{0}^{r-1}\int_{0}^{\infty }\omega \leq \frac{1%
}{2}E_{v}\left( 0\right) $.
\end{proof}

Proposition \ref{proposition nondecay} uses neither \textbf{(A2)} nor the
compactness of the support of the data. It shows that, without $%
\int_{0}^{\infty }\omega =\infty $, the energy of small solutions does not
tend to zero, so that no estimate of the form $\left( \ref{energy decay rate
3}\right) $ can hold; this is the nonlinear counterpart of the linear case $%
b\in L^{1}\left( 0,\infty \right) $ recalled in the introduction.

When $\omega $ is non-decreasing, the corresponding question (overdamping, $%
\int_{0}^{\infty }\omega ^{-1}<\infty $) is more delicate for nonlinear
damping and is not addressed here.

In the next section, we derive a weighted observability estimate for the
local energy.

\section{Weighted observability estimate}

In this section $\rho \in C^{2}\left( [0,\infty )\right) $ is a positive,
non-increasing function satisfying $\left( \ref{hyp rho}\right) $ (so that $%
\left( \ref{rho prime limit}\right) $ holds). For $-1<\beta <0$ and $\sigma
>0$ we set%
\begin{equation}
S_{\sigma }\left( t\right) =1+\sigma \int_{0}^{t}\rho \left( s\right)
ds\quad \text{and}\quad \phi _{\sigma }\left( t\right) =\rho \left( t\right)
\left( S_{\sigma }\left( t\right) \right) ^{\beta },\quad t\geq 0.
\label{phi sigma}
\end{equation}

\begin{lemma}
\label{lemma weight}Let $\sigma _{0}>0$ and $-1<\beta <0$. For every $\sigma
\in (0,\sigma _{0}]$ we have:

\begin{enumerate}
\item $\phi _{\sigma }^{\prime }\leq 0$, $\phi _{\sigma }\phi _{\sigma
}^{\prime \prime }\geq \left( \phi _{\sigma }^{\prime }\right) ^{2}$ and $%
\underset{t\rightarrow \infty }{\lim }\phi _{\sigma }^{\prime }\left(
t\right) =0$. In particular $\dint_{t}^{\infty }\frac{\left( \phi _{\sigma
}^{\prime }\left( s\right) \right) ^{2}}{\phi _{\sigma }\left( s\right) }%
ds\leq \left\vert \phi _{\sigma }^{\prime }\left( t\right) \right\vert $ for
all $t\geq 0.$

\item $\left\vert \phi _{\sigma }^{\prime \prime }\right\vert \leq
K\left\vert \phi _{\sigma }^{\prime }\right\vert $ on $[0,\infty )$, with $%
K=M+3\sigma _{0}\rho \left( 0\right) .$

\item $\left\vert \frac{\phi _{\sigma }^{\prime }\left( t\right) }{\phi
_{\sigma }\left( t\right) }\right\vert \leq \left\vert \frac{\rho ^{\prime
}\left( 0\right) }{\rho \left( 0\right) }\right\vert +\sigma _{0}\rho \left(
0\right) $ for all $t\geq 0$, and%
\begin{equation}
\eta \left( t\right) =\underset{0<\sigma \leq \sigma _{0}}{\sup }~\underset{%
s\geq t}{\sup }\left\vert \frac{\phi _{\sigma }^{\prime }\left( s\right) }{%
\phi _{\sigma }\left( s\right) }\right\vert \underset{t\rightarrow \infty }{%
\longrightarrow }0.  \label{eta}
\end{equation}
\end{enumerate}
\end{lemma}

\begin{proof}
We write $S=S_{\sigma }$ and $\phi =\phi _{\sigma }$. We have%
\begin{equation*}
\phi ^{\prime }=\rho ^{\prime }S^{\beta }+\sigma \beta \rho ^{2}S^{\beta
-1},\qquad \phi ^{\prime \prime }=\rho ^{\prime \prime }S^{\beta }+3\sigma
\beta \rho \rho ^{\prime }S^{\beta -1}+\sigma ^{2}\beta \left( \beta
-1\right) \rho ^{3}S^{\beta -2}.
\end{equation*}%
Both terms of $\phi ^{\prime }$ are non-positive, hence $\left\vert \phi
^{\prime }\right\vert =\left\vert \rho ^{\prime }\right\vert S^{\beta
}+\sigma \left\vert \beta \right\vert \rho ^{2}S^{\beta -1}$.

1. We have $\left( \log \phi \right) ^{\prime \prime }=\left( \log \rho
\right) ^{\prime \prime }+\beta \left( \log S\right) ^{\prime \prime }$. The
first term is non-negative by $\left( \ref{hyp rho}\right) $ and $\left(
\log S\right) ^{\prime \prime }=\left( \sigma \rho ^{\prime }S-\sigma
^{2}\rho ^{2}\right) S^{-2}\leq 0$, so that $\left( \log \phi \right)
^{\prime \prime }\geq 0$, that is $\phi \phi ^{\prime \prime }\geq \left(
\phi ^{\prime }\right) ^{2}$. By $\left( \ref{rho prime limit}\right) $ and
since $S\rightarrow \infty $, $\phi ^{\prime }\left( t\right) \rightarrow 0$%
. Therefore $\int_{t}^{\infty }\left( \phi ^{\prime }\right) ^{2}/\phi \leq
\int_{t}^{\infty }\phi ^{\prime \prime }=-\phi ^{\prime }\left( t\right) $.

2. Since $S\geq 1$, $\rho \leq \rho \left( 0\right) $, $\left\vert \beta
\right\vert <1$ and $1-\beta <2$, we get%
\begin{equation*}
\left\vert \phi ^{\prime \prime }\right\vert \leq \left( M+3\sigma _{0}\rho
\left( 0\right) \right) \left\vert \rho ^{\prime }\right\vert S^{\beta
}+2\sigma _{0}\rho \left( 0\right) \sigma \left\vert \beta \right\vert \rho
^{2}S^{\beta -1}\leq K\left\vert \phi ^{\prime }\right\vert .
\end{equation*}

3. We have $\frac{\phi ^{\prime }}{\phi }=\frac{\rho ^{\prime }}{\rho }+%
\frac{\sigma \beta \rho }{S}$ and, for all $\sigma >0$, $\frac{\sigma \rho
\left( s\right) }{S\left( s\right) }\leq \rho \left( 0\right) \min \left(
\sigma _{0},\left( \int_{0}^{s}\rho \right) ^{-1}\right) $. The result then
follows from $\left( \ref{rho prime limit}\right) $ and $\int_{0}^{\infty
}\rho =\infty $.
\end{proof}

The compactness argument below uses the following unique continuation
property, which is proved in \cite[Lemma 1]{daou nonlinea}. This lemma is stated there for $\Omega =\mathbb{R}^{d}\backslash O$ with $O$
compact, $d\geq 1$, but its proof applies without change on a half-line: it
only uses a cut-off to $\Omega \cap B_{2L}$, which is then a bounded interval
or the union of two bounded intervals, the observability estimate in this bounded domain, and the fact
that a time independent solution $z\in H_{D}\left( \Omega \right) $ of $%
\Delta z=0$ vanishes, which on each half-line component of $\Omega $ follows from $z=0$
at its endpoint and $\partial _{x}z\in L^{2}\left( \Omega \right) $. The proof of 
\cite[Lemma 1]{daou nonlinea} only uses that $\partial _{t}v$ vanishes on the open set $\omega
=\left\{ x\in \Omega ;~a\left( x\right) >0\right\} $, which contains $%
\left\{ \left\vert x\right\vert \geq r_{0}\right\} $, and that $\left(
\omega ,T\right) $ geometrically controls $\Omega $; the latter holds by 
\textbf{(A2)} since $T>T_{\ast }\geq T_{0}$. Moreover, a function $v$ as in
Lemma \ref{lemma uniqueness} below solves the free wave equation with finite
energy, hence $v\in C\left( \left[ 0,T\right] ;H_{D}\left( \Omega \right)
\right) \cap C^{1}\left( \left[ 0,T\right] ;L^{2}\left( \Omega \right)
\right) $, which is the class considered in \cite[Lemma 1]{daou nonlinea}.
Here and below, $H_{D}\left( \Omega \right) $ denotes the completion of $%
C_{0}^{\infty }\left( \Omega \right) $ for the norm $\left\Vert \nabla
v\right\Vert _{L^{2}\left( \Omega \right) }$ (as in \cite{Daou linear}). Its
elements are locally square integrable on $\overline{\Omega }$ (for $d\leq 2$
this uses the Dirichlet condition on $\Gamma $, see $\left( \ref{Poincare}%
\right) $ below).

\begin{lemma}
\label{lemma uniqueness}Assume \textbf{(A1)} and \textbf{(A2)}, and let $%
T>T_{\ast }$. Let $v\in L^{\infty }\left( 0,T;H_{D}\left( \Omega \right)
\right) $ with $\partial _{t}v\in L^{\infty }\left( 0,T;L^{2}\left( \Omega
\right) \right) $ satisfy%
\begin{equation*}
\partial _{t}^{2}v-\Delta v=0\text{ in }\left( 0,T\right) \times \Omega
,\quad v=0\text{ on }\left( 0,T\right) \times \Gamma ,\quad a\left( x\right)
\partial _{t}v=0\text{ in }\left( 0,T\right) \times \Omega .
\end{equation*}%
Then $v=0$.
\end{lemma}

\begin{proof}
See \cite[Lemma 1]{daou nonlinea}.
\end{proof}

\begin{proposition}
\label{proposition onservability global copy(1)}Assume \textbf{(A1)} and 
\textbf{(A2)}, and let $T>T_{\ast }$. Let $-1<\beta <0$, $R_{0}>r_{0},$ $%
\sigma _{0}>0$ and $\delta >0.$ Then there exist $C=C\left( T,\delta
,R_{0},\sigma _{0},\beta ,\rho \right) >0$ and$~t_{0}>0$ such that for all $%
0<\sigma \leq \sigma _{0},$ for all $\left( u_{0},u_{1}\right) \in
H_{D}\left( \Omega \right) \times L^{2}\left( \Omega \right) $ and for all $%
f\in L_{loc}^{2}\left( \mathbb{R}_{+},L^{2}\left( \Omega \right) \right) ,$
the solution of 
\begin{equation*}
\left\{ 
\begin{array}{lc}
\partial _{t}^{2}u-\Delta u=f\left( t,x\right) & \text{in }\mathbb{R}%
_{+}\times \Omega , \\ 
u=0 & \text{on }\mathbb{R}_{+}\times \Gamma , \\ 
u\left( 0,x\right) =u_{0}\quad \text{ and }\quad \partial _{t}u\left(
0,x\right) =u_{1}, & 
\end{array}%
\right.
\end{equation*}%
verifies the inequality 
\begin{equation}
\begin{array}{l}
\medskip \dint_{t}^{t+T}\dint_{\Omega \cap B_{R_{0}}}\phi _{\sigma }\left(
s\right) \left( \left\vert u\right\vert ^{2}+\left\vert \nabla u\right\vert
^{2}+\left\vert \partial _{t}u\right\vert ^{2}\right) dxds \\ 
\medskip \leq C\dint_{t}^{t+T}\dint_{\Omega }\phi _{\sigma }\left( s\right)
a\left( x\right) \left\vert \partial _{t}u\right\vert
^{2}dxds+C\dint_{t}^{t+T}\dint_{\Omega }\phi _{\sigma }\left( s\right)
\left\vert f\left( s,x\right) \right\vert ^{2}dxds \\ 
\medskip +C\dint_{t}^{t+T}\dint_{\Omega }\frac{\left( \phi _{\sigma
}^{\prime }\left( s\right) \right) ^{2}}{\phi _{\sigma }\left( s\right) }%
a(x)\left\vert u\right\vert ^{2}dxds+\delta \dint_{t}^{t+T}\dint_{\Omega
}\phi _{\sigma }\left( s\right) \left( \left\vert \nabla u\right\vert
^{2}+\left\vert \partial _{t}u\right\vert ^{2}\right) dxds,%
\end{array}
\label{observability}
\end{equation}%
for all $t\geq t_{0}$.
\end{proposition}

\begin{proof}
We argue by contradiction. If $\left( \ref{observability}\right) $ was
false, there would exist sequences $\left( t_{n}\right) $, $\left( \sigma
_{n}\right) \subset (0,\sigma _{0}]$, $\left( f_{n}\right) $ and a sequence
of solutions $\left( u_{n}\right) $ with finite energy such that $t_{n}\geq
n $ and, writing $\phi _{n}=\phi _{\sigma _{n}}$,%
\begin{equation}
\begin{array}{l}
\medskip m_{n}^{2}:=\dint_{t_{n}}^{t_{n}+T}\dint_{\Omega \cap B_{R_{0}}}\phi
_{n}\left( \left\vert u_{n}\right\vert ^{2}+\left\vert \nabla
u_{n}\right\vert ^{2}+\left\vert \partial _{t}u_{n}\right\vert ^{2}\right)
dxds \\ 
\medskip >n\dint_{t_{n}}^{t_{n}+T}\dint_{\Omega }\left( \phi _{n}a\left\vert
\partial _{t}u_{n}\right\vert ^{2}+\phi _{n}\left\vert f_{n}\right\vert ^{2}+%
\frac{\left( \phi _{n}^{\prime }\right) ^{2}}{\phi _{n}}a\left\vert
u_{n}\right\vert ^{2}\right) dxds \\ 
+\delta \dint_{t_{n}}^{t_{n}+T}\dint_{\Omega }\phi _{n}\left( \left\vert
\nabla u_{n}\right\vert ^{2}+\left\vert \partial _{t}u_{n}\right\vert
^{2}\right) dxds.%
\end{array}
\label{proof proposition 1 contradiction estimate obs}
\end{equation}%
In particular $m_{n}>0$. We set, for $t\in \left[ 0,T\right] ,$%
\begin{equation*}
\lambda _{n}\left( t\right) =\phi _{n}\left( t_{n}+t\right) ,\quad
U_{n}\left( t\right) =u_{n}\left( t_{n}+t\right) ,\quad v_{n}\left( t\right)
=\frac{\left( \lambda _{n}\left( t\right) \right) ^{\frac{1}{2}}U_{n}\left(
t\right) }{m_{n}},\quad \eta _{n}=\underset{\left[ 0,T\right] }{\sup }%
\left\vert \frac{\lambda _{n}^{\prime }}{\lambda _{n}}\right\vert .
\end{equation*}%
By Lemma \ref{lemma weight}, $\eta _{n}\leq \eta \left( t_{n}\right)
\rightarrow 0$ and $\left\vert \lambda _{n}^{\prime \prime }\right\vert \leq
K\left\vert \lambda _{n}^{\prime }\right\vert $. From $\left( \ref{proof
proposition 1 contradiction estimate obs}\right) $ we infer that%
\begin{equation}
\left\{ 
\begin{array}{l}
\medskip \frac{1}{m_{n}^{2}}\dint_{0}^{T}\dint_{\Omega \cap
B_{R_{0}}}\lambda _{n}\left( \left\vert U_{n}\right\vert ^{2}+\left\vert
\nabla U_{n}\right\vert ^{2}+\left\vert \partial _{t}U_{n}\right\vert
^{2}\right) dxdt=1, \\ 
\medskip \frac{1}{m_{n}^{2}}\dint_{0}^{T}\dint_{\Omega }\lambda _{n}\left(
\left\vert \nabla U_{n}\right\vert ^{2}+\left\vert \partial
_{t}U_{n}\right\vert ^{2}\right) dxdt\leq \frac{1}{\delta }, \\ 
\frac{1}{m_{n}^{2}}\dint_{0}^{T}\dint_{\Omega }\left( \lambda
_{n}a\left\vert \partial _{t}U_{n}\right\vert ^{2}+\lambda _{n}\left\vert
f_{n}\left( t_{n}+t\right) \right\vert ^{2}+\frac{\left( \lambda
_{n}^{\prime }\right) ^{2}}{\lambda _{n}}a\left\vert U_{n}\right\vert
^{2}\right) dxdt\leq \frac{1}{n}.%
\end{array}%
\right.  \label{vn contradiction}
\end{equation}%
Since $a=1$ on $\Omega \backslash B_{r_{0}}$ and $B_{r_{0}}\subset B_{R_{0}}$%
, we have $\int_{\Omega }\left\vert U_{n}\right\vert ^{2}dx\leq \int_{\Omega
\cap B_{R_{0}}}\left\vert U_{n}\right\vert ^{2}dx+\int_{\Omega }a\left\vert
U_{n}\right\vert ^{2}dx$, and therefore $\left( \ref{vn contradiction}%
\right) $ gives%
\begin{equation}
\frac{1}{m_{n}^{2}}\dint_{0}^{T}\dint_{\Omega }\frac{\left( \lambda
_{n}^{\prime }\right) ^{2}}{\lambda _{n}}\left\vert U_{n}\right\vert
^{2}dxdt\leq \eta _{n}^{2}+\frac{1}{n}\underset{n\rightarrow \infty }{%
\longrightarrow }0.  \label{u small}
\end{equation}

\textit{Step 1: the equation for }$v_{n}$\textit{.} The function $v_{n}$
vanishes on $\Gamma $ and solves $\partial _{t}^{2}v_{n}-\Delta v_{n}=h_{n}$
in $\left( 0,T\right) \times \Omega $, where%
\begin{equation*}
h_{n}=\frac{1}{m_{n}}\left( \lambda _{n}^{\frac{1}{2}}f_{n}\left(
t_{n}+t\right) +\left( \lambda _{n}^{\frac{1}{2}}\right) ^{\prime \prime
}U_{n}+\lambda _{n}^{\prime }\lambda _{n}^{-\frac{1}{2}}\partial
_{t}U_{n}\right) .
\end{equation*}%
Since $\left( \lambda _{n}^{\frac{1}{2}}\right) ^{\prime \prime }=\frac{1}{2}%
\lambda _{n}^{\prime \prime }\lambda _{n}^{-\frac{1}{2}}-\frac{1}{4}\left(
\lambda _{n}^{\prime }\right) ^{2}\lambda _{n}^{-\frac{3}{2}}$, we have $%
\left\vert \left( \lambda _{n}^{\frac{1}{2}}\right) ^{\prime \prime
}\right\vert \leq \left( \frac{K}{2}+\frac{\eta _{n}}{4}\right) \left\vert
\lambda _{n}^{\prime }\right\vert \lambda _{n}^{-\frac{1}{2}}$ and $%
\left\vert \lambda _{n}^{\prime }\lambda _{n}^{-\frac{1}{2}}\partial
_{t}U_{n}\right\vert ^{2}\leq \eta _{n}^{2}\lambda _{n}\left\vert \partial
_{t}U_{n}\right\vert ^{2}$. Using $\left( \ref{vn contradiction}\right) $
and $\left( \ref{u small}\right) $, we deduce%
\begin{equation}
\dint_{0}^{T}\dint_{\Omega }\left\vert h_{n}\right\vert ^{2}dxdt\leq 3\left( 
\frac{1}{n}+\left( \frac{K}{2}+\frac{\eta _{n}}{4}\right) ^{2}\left( \eta
_{n}^{2}+\frac{1}{n}\right) +\frac{\eta _{n}^{2}}{\delta }\right) \underset{%
n\rightarrow \infty }{\longrightarrow }0.
\label{proof of proposition 5 fn converge obs}
\end{equation}

\textit{Step 2: bounds for }$v_{n}$\textit{.} We have $\partial _{t}v_{n}=%
\frac{1}{m_{n}}\lambda _{n}^{\frac{1}{2}}\partial _{t}U_{n}+\frac{1}{2m_{n}}%
\lambda _{n}^{\prime }\lambda _{n}^{-\frac{1}{2}}U_{n}$ and $\nabla v_{n}=%
\frac{1}{m_{n}}\lambda _{n}^{\frac{1}{2}}\nabla U_{n}$. Hence, by $\left( %
\ref{vn contradiction}\right) $ and $\left( \ref{u small}\right) $,%
\begin{equation}
\dint_{0}^{T}\dint_{\Omega }a\left( x\right) \left\vert \partial
_{t}v_{n}\right\vert ^{2}dxdt\leq \frac{2}{n}+\frac{1}{2n}\underset{%
n\rightarrow \infty }{\longrightarrow }0,
\label{proof of proposition 5 adtun converge obs}
\end{equation}%
\begin{equation}
\dint_{0}^{T}E_{v_{n}}\left( t\right) dt\leq \frac{1}{\delta }+\frac{1}{4}%
\left( \eta _{n}^{2}+\frac{1}{n}\right) ,  \label{integral energy vn}
\end{equation}%
and%
\begin{equation}
\underset{n\rightarrow \infty }{\lim }\dint_{0}^{T}\dint_{\Omega \cap
B_{R_{0}}}\left( \left\vert v_{n}\right\vert ^{2}+\left\vert \nabla
v_{n}\right\vert ^{2}+\left\vert \partial _{t}v_{n}\right\vert ^{2}\right)
dxdt=1.  \label{contradiction consequence}
\end{equation}%
Moreover, since $\frac{d}{dt}E_{v_{n}}=\int_{\Omega }h_{n}\partial
_{t}v_{n}dx$, we have $\left\vert \frac{d}{dt}\sqrt{E_{v_{n}}}\right\vert
\leq \frac{1}{\sqrt{2}}\left\Vert h_{n}\left( t\right) \right\Vert _{L^{2}}$%
. Integrating between $s$ and $t$ and averaging in $s\in \left[ 0,T\right] $%
, we get with $\left( \ref{proof of proposition 5 fn converge obs}\right) $
and $\left( \ref{integral energy vn}\right) $%
\begin{equation}
\underset{\left[ 0,T\right] }{\sup }E_{v_{n}}\left( t\right) \leq 2\left( 
\frac{1}{T}\dint_{0}^{T}E_{v_{n}}\left( s\right) ds+\frac{T}{2}\left\Vert
h_{n}\right\Vert _{L^{2}\left( \left( 0,T\right) \times \Omega \right)
}^{2}\right) \leq C_{T},  \label{Linfini bound}
\end{equation}%
for $n$ large enough.

\textit{Step 3: the weak limit.} By $\left( \ref{Linfini bound}\right) $, up
to a subsequence, $v_{n}\rightharpoonup v$ weakly-$\ast $ in $L^{\infty
}\left( 0,T;H_{D}\left( \Omega \right) \right) $ and $\partial
_{t}v_{n}\rightharpoonup \partial _{t}v$ weakly-$\ast $ in $L^{\infty
}\left( 0,T;L^{2}\left( \Omega \right) \right) $. Passing to the limit, and
using $\left( \ref{proof of proposition 5 fn converge obs}\right) $ and $%
\left( \ref{proof of proposition 5 adtun converge obs}\right) $, we get%
\begin{equation*}
\left\{ 
\begin{array}{ll}
\partial _{t}^{2}v-\Delta v=0 & \text{in }\left( 0,T\right) \times \Omega ,
\\ 
v=0 & \text{on }\left( 0,T\right) \times \Gamma , \\ 
a\left( x\right) \partial _{t}v=0 & \text{in }\left( 0,T\right) \times
\Omega .%
\end{array}%
\right.
\end{equation*}%
Since $T>T_{\ast }$, Lemma \ref{lemma uniqueness} gives $v=0.$ By the
Rellich theorem (Aubin--Lions lemma), $v_{n}\rightarrow 0$ strongly in $%
L^{2}\left( \left( 0,T\right) \times \left( \Omega \cap B_{R_{0}}\right)
\right) $.

\textit{Step 4: strong convergence.} Let $\mu $ be a microlocal defect
measure associated (up to a subsequence) with $\left( v_{n}\right) $ on $%
\left( 0,T\right) \times \Omega $, in the sense of \cite{Gerard1} in the
interior and of Burq and Lebeau \cite{BL} up to the boundary. Since $%
h_{n}\rightarrow 0$ in $L^{2}\left( \left( 0,T\right) \times \Omega \right) $
and $v_{n}=0$ on $\Gamma $, the measure $\mu $ is supported in the
characteristic set of the wave operator and is invariant along the
generalized bicharacteristic flow \cite{Gerard1,BL} (the generalized
bicharacteristics being those of Melrose and Sj\"{o}strand \cite{MS}). By $%
\left( \ref{proof of proposition 5 adtun converge obs}\right) $, $\mu =0$
above $\left( 0,T\right) \times \left\{ a>0\right\} $. Let $\left(
t,x\right) \in \left( 0,T\right) \times \Omega $. Since $T>2T_{0}$, by 
\textbf{(A2)} (applied forward in time if $t\leq T/2$ and backward in time
if $t>T/2$) every generalized bicharacteristic through a point above $\left(
t,x\right) $ meets $\left( 0,T\right) \times \left\{ a>0\right\} $. Hence $%
\mu =0$, which means that $\nabla v_{n}\rightarrow 0$ and $\partial
_{t}v_{n}\rightarrow 0$ strongly in $L_{loc}^{2}\left( \left( 0,T\right)
\times \overline{\Omega }\right) $. Consequently, since $v_{n}\rightarrow 0$
strongly in $L^{2}\left( \left( 0,T\right) \times \left( \Omega \cap
B_{R_{0}}\right) \right) $ by Step 3, for every $0<s_{0}<T/2$,%
\begin{equation*}
\begin{array}{l}
\medskip \underset{n\rightarrow \infty }{\lim \sup }\dint_{0}^{T}\dint_{%
\Omega \cap B_{R_{0}}}\left( \left\vert v_{n}\right\vert ^{2}+\left\vert
\nabla v_{n}\right\vert ^{2}+\left\vert \partial _{t}v_{n}\right\vert
^{2}\right) dxdt \\ 
\medskip =\underset{n\rightarrow \infty }{\lim \sup }\dint_{0}^{T}\dint_{%
\Omega \cap B_{R_{0}}}\left( \left\vert \nabla v_{n}\right\vert
^{2}+\left\vert \partial _{t}v_{n}\right\vert ^{2}\right) dxdt \\ 
\leq \underset{n\rightarrow \infty }{\lim \sup }\left(
\dint_{0}^{s_{0}}+\dint_{T-s_{0}}^{T}\right) 2E_{v_{n}}\left( t\right)
dt\leq 4s_{0}C_{T},%
\end{array}%
\end{equation*}%
where we have used $\left( \ref{Linfini bound}\right) $. Letting $%
s_{0}\rightarrow 0$ we obtain a contradiction with $\left( \ref%
{contradiction consequence}\right) $.
\end{proof}

\begin{corollary}
\label{proposition onservability global}Assume \textbf{(A1)} and \textbf{(A2)%
}, and let $T>T_{\ast },$~$-1<\beta <0,~R_{0}>r_{0}$ and $\delta >0.$ For $%
R\geq 1$ we set%
\begin{equation*}
\phi _{R}\left( t\right) =\rho \left( t\right) \left( R+\int_{0}^{t}\rho
\left( s\right) ds\right) ^{\beta },\quad t\geq 0.
\end{equation*}%
Then there exist $C=C\left( T,\delta ,R_{0},\beta ,\rho \right) >0$ and$%
~t_{0}>0$, independent of $R\geq 1$, such that for all $\left(
u_{0},u_{1}\right) \in H_{D}\left( \Omega \right) \times L^{2}\left( \Omega
\right) $ and for all $f\in L_{loc}^{2}\left( \mathbb{R}_{+},L^{2}\left(
\Omega \right) \right) ,$ the solution of the problem of Proposition \ref%
{proposition onservability global copy(1)} verifies $\left( \ref%
{observability}\right) $ with $\phi _{\sigma }$ replaced by $\phi _{R}$, for
all $t\geq t_{0}.$
\end{corollary}

\begin{proof}
We have $\phi _{R}=R^{\beta }\phi _{1/R}$, where $\phi _{1/R}$ is given by $%
\left( \ref{phi sigma}\right) $ with $\sigma =1/R\in (0,1]$. Since every
term of $\left( \ref{observability}\right) $ is homogeneous of degree one
with respect to the weight, the result follows from Proposition \ref%
{proposition onservability global copy(1)} with $\sigma _{0}=1$.
\end{proof}

\section{Proof of Theorem 1}

\subsection{Weights and constants}

Let $\gamma $ satisfy $\left( \ref{gamma condition}\right) $ and set $\beta
=\gamma -1$. Then $-1<\beta <\frac{r-3}{r+3}<0$ and $r-1-\beta >0$. We set%
\begin{equation}
\mu =1-\frac{\left( r+1\right) \left( \beta +1\right) }{2\left( r-1-\beta
\right) }.  \label{mu}
\end{equation}%
The condition $\beta <\frac{r-3}{r+3}$ is equivalent to $\left( r+1\right)
\left( \beta +1\right) <2\left( r-1-\beta \right) $, that is $\mu >0$. We fix%
\begin{equation}
\begin{array}{c}
\medskip k_{3}=1,\quad k_{2}=r+1,\quad \epsilon =\frac{r+1}{r-1-\beta }%
,\quad \vartheta =\frac{\left( r+1\right) \mu }{\beta +1}, \\ 
k=\vartheta +\left( r+1\right) \epsilon ,\quad c=\frac{\left( r+1\right) \mu 
}{2}.%
\end{array}
\label{constants}
\end{equation}%
A direct computation shows that%
\begin{equation}
k_{2}-\frac{k\left( \beta +1\right) }{2}=c,\quad k-\epsilon k_{3}-\frac{%
r\epsilon k_{2}}{r+1}=\vartheta ,\quad rk_{3}+\frac{k_{2}}{r+1}%
=k_{3}\epsilon \left( r-1-\beta \right) .  \label{Xt proof k estimate}
\end{equation}%
For $R\geq 1$ we define%
\begin{equation}
\begin{array}{l}
\medskip S\left( t\right) =R+\int_{0}^{t}\rho \left( s\right) ds,\quad \phi
\left( t\right) =\rho \left( t\right) \left( S\left( t\right) \right)
^{\beta },\quad \Phi \left( t\right) =\left( S\left( t\right) \right)
^{\beta +1}, \\ 
\medskip \psi \left( t\right) =\epsilon ^{1-r}\omega \left( t\right) \left(
\rho \left( t\right) \right) ^{r}\left( S\left( t\right) \right) ^{\beta
+1-r}, \\ 
\xi \left( t\right) =\dint_{t}^{\infty }\frac{\left( \phi ^{\prime }\left(
s\right) \right) ^{2}}{\phi \left( s\right) }ds+\left( \rho \left( t\right)
\right) ^{2}\left( S\left( t\right) \right) ^{\beta -1}.%
\end{array}
\label{weights}
\end{equation}%
Note that $\phi =\phi _{R}$ is the weight of Corollary \ref{proposition
onservability global}, and $\phi =R^{\beta }\phi _{1/R}$, so that Lemma \ref%
{lemma weight} (with $\sigma _{0}=1$) applies to $\phi $. We collect the
properties of these weights that will be used below. We have $S\geq R\geq 1$
and%
\begin{equation}
\Phi ^{\prime }=\left( \beta +1\right) \phi ,\quad \frac{\phi ^{r+1}}{\Phi
^{r}}=\rho ^{r+1}S^{\beta -r},\quad \psi ^{\frac{r+1}{r}}\left( \epsilon
\omega \Phi \right) ^{-\frac{1}{r}}=\epsilon ^{-r}\omega \rho ^{r+1}S^{\beta
-r},\quad \frac{\phi ^{2}}{\Phi }=\rho ^{2}S^{\beta -1}.
\label{weights identities}
\end{equation}%
By $\left( \ref{omega rho r}\right) $ and $\beta +1-r<0,$%
\begin{equation}
-\psi ^{\prime }=\epsilon ^{1-r}\left( r-1-\beta \right) \omega \rho
^{r+1}S^{\beta -r}-\epsilon ^{1-r}\left( \omega \rho ^{r}\right) ^{\prime
}S^{\beta +1-r}\geq \epsilon ^{1-r}\left( r-1-\beta \right) \omega \rho
^{r+1}S^{\beta -r}.  \label{case two proof esti 1}
\end{equation}%
We write $\xi =\xi _{1}+\xi _{2}$, with $\xi _{1}\left( t\right)
=\int_{t}^{\infty }\left( \phi ^{\prime }\right) ^{2}/\phi $ and $\xi
_{2}=\rho ^{2}S^{\beta -1}$. By Lemma \ref{lemma weight}, $\xi _{1}\leq
\left\vert \phi ^{\prime }\right\vert $, hence $\xi _{1}^{2}/\phi \leq
\left( \phi ^{\prime }\right) ^{2}/\phi =-\xi _{1}^{\prime }$. Moreover $%
-\xi _{2}^{\prime }=-2\rho \rho ^{\prime }S^{\beta -1}+\left( 1-\beta
\right) \rho ^{3}S^{\beta -2}\geq \rho ^{3}S^{\beta -2}=\xi _{2}^{2}/\phi $.
Therefore%
\begin{equation}
\frac{\xi ^{2}}{\phi }\leq -2\xi ^{\prime }\quad \text{and}\quad -\xi
^{\prime }\geq \frac{\left( \phi ^{\prime }\right) ^{2}}{\phi }.
\label{xi properties}
\end{equation}%
Finally, by Lemma \ref{lemma weight},%
\begin{equation}
\left\vert \frac{\phi ^{\prime }\left( t\right) }{\phi \left( t\right) }%
\right\vert \leq L_{0}:=\left\vert \frac{\rho ^{\prime }\left( 0\right) }{%
\rho \left( 0\right) }\right\vert +\rho \left( 0\right) ,\quad t\geq 0.
\label{L0}
\end{equation}%
We denote by $C_{P}$ a constant such that%
\begin{equation}
\dint_{\Omega \cap B_{r_{0}}}\left\vert v\right\vert ^{2}dx\leq
C_{P}\dint_{\Omega }\left\vert \nabla v\right\vert ^{2}dx,\quad \text{for
all }v\in H_{D}\left( \Omega \right) .  \label{Poincare}
\end{equation}%
For $d\geq 3$ this follows from the Sobolev embedding, for $d=2$ from the
fact that $O$ has non-empty interior, and for $d=1$ from $v=0$ on $\Gamma $, which gives $\left\vert v\left( x\right)
\right\vert ^{2}\leq \left\vert x-x_{\Gamma }\right\vert \int_{\Omega }\left\vert \partial _{x}v\right\vert
^{2}dx$, where $x_{\Gamma }\in \Gamma $ is the endpoint of the component of $%
\Omega $ which contains $x$. Note that $\left( \ref{Poincare}\right) $ fails for $\Omega =%
\mathbb{R}^{d}$, $d\leq 2$; this is why the case $\Omega =\mathbb{R}$ is not
covered by our method when $d=1$.

\begin{lemma}
\label{proposition weighted energy}Let $u$ be a solution of $\left( \ref%
{system intro}\right) $ with initial data $\left( u_{0},u_{1}\right) \in
\left( H^{2}\left( \Omega \right) \cap H_{0}^{1}\left( \Omega \right)
\right) \times H_{0}^{1}\left( \Omega \right) $. Let $\chi \in C^{1}\left(
[0,\infty )\right) $ and set $E_{\chi }\left( u\right) \left( t\right) =%
\frac{1}{2}\chi \left( t\right) \dint_{\Omega }\left( \left\vert \nabla
u\left( t\right) \right\vert ^{2}+\left\vert \partial _{t}u\left( t\right)
\right\vert ^{2}\right) dx.$ Then%
\begin{equation}
E_{\chi }\left( u\right) \left( t\right) +\dint_{s}^{t}\dint_{\Omega
}a(x)\omega \left( \tau \right) \chi \left( \tau \right) \left\vert \partial
_{t}u\right\vert ^{r+1}dxd\tau =E_{\chi }\left( u\right) \left( s\right)
+\dint_{s}^{t}E_{\chi ^{\prime }}\left( u\right) \left( \tau \right) d\tau ,
\label{weighted energy}
\end{equation}%
for every $t\geq s\geq 0.$ In particular, with $\Phi $ given by $\left( \ref%
{weights}\right) $,%
\begin{equation}
E_{\Phi }\left( u\right) \left( t\right) +\dint_{s}^{t}\dint_{\Omega
}a(x)\omega \Phi \left\vert \partial _{t}u\right\vert ^{r+1}dxd\tau =E_{\Phi
}\left( u\right) \left( s\right) +\frac{\beta +1}{2}\dint_{s}^{t}\dint_{%
\Omega }\phi \left( \left\vert \nabla u\right\vert ^{2}+\left\vert \partial
_{t}u\right\vert ^{2}\right) dxd\tau .  \label{energy thm 2}
\end{equation}
\end{lemma}

\begin{proof}
$\left( \ref{weighted energy}\right) $ follows from $\frac{d}{dt}E_{\chi
}\left( u\right) \left( t\right) =E_{\chi ^{\prime }}\left( u\right) \left(
t\right) -\omega \left( t\right) \chi \left( t\right) \dint_{\Omega
}a(x)\left\vert \partial _{t}u\right\vert ^{r+1}dx$, and $\left( \ref{energy
thm 2}\right) $ follows from $\Phi ^{\prime }=\left( \beta +1\right) \phi $.
\end{proof}

\subsection{A Lyapunov functional}

\begin{proposition}
\label{lemma xt log copy(2)}Let $u$ be the solution of $\left( \ref{system
intro}\right) $ with initial data in $\left( H^{2}\left( \Omega \right) \cap
H_{0}^{1}\left( \Omega \right) \right) \times H_{0}^{1}\left( \Omega \right) 
$. Let $k_{1}\geq \max \left( k_{2},\frac{k_{2}^{2}}{k}\right) $ and set%
\begin{equation}
\begin{array}{l}
\medskip X\left( t\right) =k_{2}\dint_{\Omega }u\left( t\right) \partial
_{t}u\left( t\right) \phi \left( t\right) dx+k_{3}\dint_{\Omega }a\left(
x\right) \psi \left( t\right) \left\vert u\left( t\right) \right\vert
^{r+1}dx \\ 
\medskip +k_{1}\dint_{\Omega }\xi \left( t\right) a(x)\left\vert u\left(
t\right) \right\vert ^{2}dx+\frac{k}{2}\dint_{\Omega }\Phi \left( t\right)
\left( \left\vert \nabla u\left( t\right) \right\vert ^{2}+\left\vert
\partial _{t}u\left( t\right) \right\vert ^{2}\right) dx.%
\end{array}
\label{Xt definittion}
\end{equation}%
We set $K_{1}=4k_{1}+\frac{5}{2}k_{2}$ and $K_{2}=\frac{k_{2}}{2}\left(
5+L_{0}^{2}\right) $.

\begin{enumerate}
\item For all $t,\tau \geq 0$ we have%
\begin{equation}
\begin{array}{l}
\medskip X\left( t+\tau \right) -X\left( t\right) +c\dint_{t}^{t+\tau
}\dint_{\Omega }\left( \left\vert \nabla u\right\vert ^{2}+\left\vert
\partial _{t}u\right\vert ^{2}\right) \phi \left( s\right) dxds \\ 
\medskip +\frac{k_{1}-k_{2}}{2}\dint_{t}^{t+\tau }\dint_{\Omega }\frac{%
\left( \phi ^{\prime }\left( s\right) \right) ^{2}}{\phi \left( s\right) }%
a(x)\left\vert u\right\vert ^{2}dxds+\vartheta \dint_{t}^{t+\tau
}\dint_{\Omega }\omega \left( s\right) \Phi \left( s\right) a(x)\left\vert
\partial _{t}u\right\vert ^{r+1}dxds \\ 
\medskip \leq K_{1}\dint_{t}^{t+\tau }\dint_{\Omega }\phi \left( s\right)
a(x)\left\vert \partial _{t}u\right\vert ^{2}dxds+K_{2}\dint_{t}^{t+\tau
}\dint_{\Omega \cap B_{r_{0}}}\phi \left( s\right) \left( \left\vert
\partial _{t}u\right\vert ^{2}+\left\vert u\right\vert ^{2}\right) dxds.%
\end{array}
\label{Xt theorem 2}
\end{equation}

\item If $R\geq \rho \left( 0\right) \frac{k_{2}}{k}\sqrt{8C_{P}}$, then%
\begin{equation}
X\left( t\right) \geq \frac{k}{2}\Phi \left( t\right) E_{u}\left( t\right)
\geq 0,\quad t\geq 0.  \label{Xt positive}
\end{equation}

\item There exists a constant $C_{3}>0$, which does not depend on $R\geq 1$
nor on the initial data, such that%
\begin{equation}
X\left( t\right) \leq C_{3}\left( \left( 1+t\right) E_{u}\left( 0\right)
+\left\Vert u_{0}\right\Vert _{L^{2}}^{2}+\left\Vert u_{0}\right\Vert
_{L^{r+1}}^{r+1}\right) +kR^{\beta +1}E_{u}\left( 0\right) ,\quad t\geq 0.
\label{Xt bound}
\end{equation}
\end{enumerate}
\end{proposition}

\begin{proof}
\ 

\begin{enumerate}
\item We set $g\left( v\right) =\left\vert v\right\vert ^{r-1}v$ and%
\begin{equation*}
X^{0}\left( t\right) =k_{2}\dint_{\Omega }u\partial _{t}u\phi \left(
t\right) dx+k_{3}\dint_{\Omega }a\left( x\right) \psi \left( t\right)
\left\vert u\right\vert ^{r+1}dx+k_{1}\dint_{\Omega }\xi \left( t\right)
a(x)\left\vert u\right\vert ^{2}dx.
\end{equation*}%
Using the equation and the boundary condition, we obtain%
\begin{equation}
\begin{array}{l}
\medskip \frac{d}{dt}X^{0}\left( t\right) =-k_{2}\omega \phi \dint_{\Omega
}a(x)ug\left( \partial _{t}u\right) dx+k_{2}\phi ^{\prime }\dint_{\Omega
}u\partial _{t}udx+k_{2}\phi \dint_{\Omega }\left( \left\vert \partial
_{t}u\right\vert ^{2}-\left\vert \nabla u\right\vert ^{2}\right) dx \\ 
\medskip +k_{3}\left( r+1\right) \psi \dint_{\Omega }a\left( x\right)
\left\vert u\right\vert ^{r-1}u\partial _{t}udx+k_{3}\psi ^{\prime
}\dint_{\Omega }a\left( x\right) \left\vert u\right\vert ^{r+1}dx \\ 
+2k_{1}\xi \dint_{\Omega }a(x)u\partial _{t}udx+k_{1}\xi ^{\prime
}\dint_{\Omega }a(x)\left\vert u\right\vert ^{2}dx.%
\end{array}
\label{Xt thm2}
\end{equation}%
\textit{The terms with }$\left\vert u\right\vert ^{r+1}$\textit{.} By
Young's inequality with exponents $\frac{r+1}{r}$ and $r+1$, and $\left( \ref%
{weights identities}\right) $,%
\begin{equation}
\left\vert k_{2}\omega \phi \dint_{\Omega }a(x)ug\left( \partial
_{t}u\right) dx\right\vert \leq \frac{r\epsilon k_{2}}{r+1}\omega \Phi
\dint_{\Omega }a\left\vert \partial _{t}u\right\vert ^{r+1}dx+\frac{\epsilon
^{-r}k_{2}}{r+1}\omega \rho ^{r+1}S^{\beta -r}\dint_{\Omega }a\left\vert
u\right\vert ^{r+1}dx,  \label{case two proof esti 4}
\end{equation}%
and%
\begin{equation}
\left\vert k_{3}\left( r+1\right) \psi \dint_{\Omega }a\left\vert
u\right\vert ^{r-1}u\partial _{t}udx\right\vert \leq \epsilon k_{3}\omega
\Phi \dint_{\Omega }a\left\vert \partial _{t}u\right\vert
^{r+1}dx+rk_{3}\epsilon ^{-r}\omega \rho ^{r+1}S^{\beta -r}\dint_{\Omega
}a\left\vert u\right\vert ^{r+1}dx.  \label{case two proof esti 2}
\end{equation}%
By $\left( \ref{case two proof esti 1}\right) $ and the last identity of $%
\left( \ref{Xt proof k estimate}\right) $,%
\begin{equation}
k_{3}\psi ^{\prime }+\epsilon ^{-r}\left( rk_{3}+\frac{k_{2}}{r+1}\right)
\omega \rho ^{r+1}S^{\beta -r}\leq \epsilon ^{-r}\left( rk_{3}+\frac{k_{2}}{%
r+1}-k_{3}\epsilon \left( r-1-\beta \right) \right) \omega \rho
^{r+1}S^{\beta -r}=0.  \label{Xt thm2 1}
\end{equation}

\textit{The terms with }$\xi $\textit{.} By $\left( \ref{xi properties}%
\right) $,%
\begin{equation}
\begin{array}{l}
\medskip 2k_{1}\xi \dint_{\Omega }a\left\vert u\right\vert \left\vert
\partial _{t}u\right\vert dx+k_{1}\xi ^{\prime }\dint_{\Omega }a\left\vert
u\right\vert ^{2}dx \\ 
\medskip \leq \frac{k_{1}}{4}\frac{\xi ^{2}}{\phi }\dint_{\Omega
}a\left\vert u\right\vert ^{2}dx+4k_{1}\phi \dint_{\Omega }a\left\vert
\partial _{t}u\right\vert ^{2}dx+k_{1}\xi ^{\prime }\dint_{\Omega
}a\left\vert u\right\vert ^{2}dx \\ 
\leq -\frac{k_{1}}{2}\frac{\left( \phi ^{\prime }\right) ^{2}}{\phi }%
\dint_{\Omega }a\left\vert u\right\vert ^{2}dx+4k_{1}\phi \dint_{\Omega
}a\left\vert \partial _{t}u\right\vert ^{2}dx.%
\end{array}
\label{Xt thm2 0}
\end{equation}

\textit{The term with }$\phi ^{\prime }$\textit{.} Since $a\left( x\right)
=1 $ for $\left\vert x\right\vert \geq r_{0},$ we have for every $v\in
L^{2}\left( \Omega \right) $%
\begin{equation}
\dint_{\Omega }\left\vert v\right\vert ^{2}dx\leq \dint_{\Omega \cap
B_{r_{0}}}\left\vert v\right\vert ^{2}dx+\dint_{\Omega }a\left( x\right)
\left\vert v\right\vert ^{2}dx.  \label{split}
\end{equation}%
Using Young's inequality, $\left( \ref{split}\right) $ and $\left( \ref{L0}%
\right) ,$ we get%
\begin{equation}
\begin{array}{l}
\medskip \left\vert k_{2}\phi ^{\prime }\dint_{\Omega }u\partial
_{t}udx\right\vert \leq \frac{k_{2}}{2}\frac{\left( \phi ^{\prime }\right)
^{2}}{\phi }\dint_{\Omega }\left\vert u\right\vert ^{2}dx+\frac{k_{2}}{2}%
\phi \dint_{\Omega }\left\vert \partial _{t}u\right\vert ^{2}dx \\ 
\leq \frac{k_{2}}{2}\frac{\left( \phi ^{\prime }\right) ^{2}}{\phi }%
\dint_{\Omega }a\left\vert u\right\vert ^{2}dx+\frac{k_{2}}{2}\phi
\dint_{\Omega \cap B_{r_{0}}}\left( L_{0}^{2}\left\vert u\right\vert
^{2}+\left\vert \partial _{t}u\right\vert ^{2}\right) dx+\frac{k_{2}}{2}\phi
\dint_{\Omega }a\left\vert \partial _{t}u\right\vert ^{2}dx.%
\end{array}
\label{estimate k2derivative}
\end{equation}

\textit{The last term of the first line of }$\left( \ref{Xt thm2}\right) $%
\textit{.} By $\left( \ref{split}\right) ,$%
\begin{equation}
\dint_{\Omega }\left( \left\vert \partial _{t}u\right\vert ^{2}-\left\vert
\nabla u\right\vert ^{2}\right) dx\leq 2\dint_{\Omega \cap
B_{r_{0}}}\left\vert \partial _{t}u\right\vert ^{2}dx+2\dint_{\Omega
}a\left\vert \partial _{t}u\right\vert ^{2}dx-\dint_{\Omega }\left(
\left\vert \partial _{t}u\right\vert ^{2}+\left\vert \nabla u\right\vert
^{2}\right) dx.  \label{Xt thm 2v 4}
\end{equation}

Plugging $\left( \ref{case two proof esti 4}\right) $--$\left( \ref{Xt thm
2v 4}\right) $ in $\left( \ref{Xt thm2}\right) $, integrating between $t$
and $t+\tau $ and adding $\left( \ref{energy thm 2}\right) $ multiplied by $%
k $, we get $\left( \ref{Xt theorem 2}\right) $ with the coefficients $k_{2}-%
\frac{k\left( \beta +1\right) }{2}$ and $k-\epsilon k_{3}-\frac{r\epsilon
k_{2}}{r+1}$ in front of the third and fifth terms of the left-hand side. By 
$\left( \ref{Xt proof k estimate}\right) $ these coefficients are equal to $%
c $ and $\vartheta $ respectively.

\item By Young's inequality, $\left( \ref{weights identities}\right) $, $%
\left( \ref{split}\right) $ and $\left( \ref{Poincare}\right) $,%
\begin{equation*}
\begin{array}{l}
\medskip \left\vert k_{2}\phi \dint_{\Omega }u\partial _{t}udx\right\vert
\leq \frac{k}{4}\Phi \dint_{\Omega }\left\vert \partial _{t}u\right\vert
^{2}dx+\frac{k_{2}^{2}}{k}\rho ^{2}S^{\beta -1}\dint_{\Omega }\left\vert
u\right\vert ^{2}dx \\ 
\leq \frac{k}{4}\Phi \dint_{\Omega }\left\vert \partial _{t}u\right\vert
^{2}dx+\frac{k_{2}^{2}}{k}C_{P}\frac{\rho ^{2}}{S^{2}}\Phi \dint_{\Omega
}\left\vert \nabla u\right\vert ^{2}dx+\frac{k_{2}^{2}}{k}\xi \dint_{\Omega
}a\left\vert u\right\vert ^{2}dx,%
\end{array}%
\end{equation*}%
where we have used $\rho ^{2}S^{\beta -1}=\xi _{2}\leq \xi $. Since $\rho
/S\leq \rho \left( 0\right) /R$, the assumption on $R$ gives $\frac{k_{2}^{2}%
}{k}C_{P}\frac{\rho ^{2}}{S^{2}}\leq \frac{k}{8}$. Since $k_{1}\geq \frac{%
k_{2}^{2}}{k}$ and $\psi \geq 0$, we obtain $X\left( t\right) \geq \frac{k}{4%
}\Phi \dint_{\Omega }\left( \left\vert \nabla u\right\vert ^{2}+\left\vert
\partial _{t}u\right\vert ^{2}\right) dx$, which is $\left( \ref{Xt positive}%
\right) $.

\item By $\left( \ref{Xt theorem 2}\right) $ (dropping the non-negative
terms of the left-hand side), $\left( \ref{Poincare}\right) $, $\phi \leq
\rho \left( 0\right) R^{\beta }\leq \rho \left( 0\right) $ and $E_{u}\left(
s\right) \leq E_{u}\left( 0\right) $,%
\begin{equation*}
X\left( t\right) \leq X\left( 0\right) +2\left( K_{1}\left\Vert a\right\Vert
_{L^{\infty }}+K_{2}\left( 1+C_{P}\right) \right) \rho \left( 0\right)
tE_{u}\left( 0\right) .
\end{equation*}%
Moreover, since $R\geq 1$, $\beta <0$, $\beta +1-r<0$ and $\xi \left(
0\right) \leq \left\vert \phi ^{\prime }\left( 0\right) \right\vert +\rho
\left( 0\right) ^{2}R^{\beta -1}\leq \left\vert \rho ^{\prime }\left(
0\right) \right\vert +2\rho \left( 0\right) ^{2}$,%
\begin{equation}
\begin{array}{l}
\medskip X\left( 0\right) \leq k_{2}\rho \left( 0\right) \left( \frac{1}{2}%
\left\Vert u_{0}\right\Vert _{L^{2}}^{2}+E_{u}\left( 0\right) \right)
+k_{3}\epsilon ^{1-r}\omega \left( 0\right) \rho \left( 0\right)
^{r}\left\Vert a\right\Vert _{L^{\infty }}\left\Vert u_{0}\right\Vert
_{L^{r+1}}^{r+1} \\ 
+k_{1}\left( \left\vert \rho ^{\prime }\left( 0\right) \right\vert +2\rho
\left( 0\right) ^{2}\right) \left\Vert a\right\Vert _{L^{\infty }}\left\Vert
u_{0}\right\Vert _{L^{2}}^{2}+kR^{\beta +1}E_{u}\left( 0\right) ,%
\end{array}
\label{Xt bound 5}
\end{equation}%
and we obtain $\left( \ref{Xt bound}\right) .$
\end{enumerate}
\end{proof}

\subsection{Estimate of the right-hand side}

\begin{lemma}
\label{Lemma estimate 2 and 2r}Let $\kappa >0$ and let $u$ be the solution
of $\left( \ref{system intro}\right) $ with initial data $\left(
u_{0},u_{1}\right) \in \left( H^{2}\left( \Omega \right) \cap
H_{0}^{1}\left( \Omega \right) \right) \times H_{0}^{1}\left( \Omega \right) 
$ supported in $B_{R_{1}}$. There exist constants $C_{1},C_{2}>0$, which do
not depend on $R\geq 1$, $R_{1}$, $0\leq \tau _{1}<\tau _{2}$ nor on the
initial data, such that%
\begin{equation}
\kappa \dint_{\tau _{1}}^{\tau _{2}}\dint_{\Omega }a\phi \left\vert \partial
_{t}u\right\vert ^{2}dxds\leq \frac{\vartheta }{4}\dint_{\tau _{1}}^{\tau
_{2}}\dint_{\Omega }\omega \Phi a\left\vert \partial _{t}u\right\vert
^{r+1}dxds+C_{1}\left( 1+R_{1}\right) ^{d}J_{1}\left( \gamma \right) ,
\label{poly 2}
\end{equation}%
and%
\begin{equation}
\kappa \dint_{\tau _{1}}^{\tau _{2}}\dint_{\Omega }a\omega ^{2}\phi
\left\vert \partial _{t}u\right\vert ^{2r}dxds\leq \frac{\vartheta }{4}%
\dint_{\tau _{1}}^{\tau _{2}}\dint_{\Omega }\omega \Phi a\left\vert \partial
_{t}u\right\vert ^{r+1}dxds+C_{2}J_{2}\left( \gamma \right) \mathcal{E}_{1}^{%
\frac{p}{2}}.  \label{poly1}
\end{equation}
\end{lemma}

\begin{proof}
1. Let $\zeta >0$. By Young's inequality with exponents $\frac{r+1}{2}$ and $%
\frac{r+1}{r-1}$, and since $\phi ^{\frac{r+1}{r-1}}\Phi ^{-\frac{2}{r-1}%
}=\rho ^{\frac{r+1}{r-1}}S^{\beta -\frac{2}{r-1}}$,%
\begin{equation*}
\phi \left\vert \partial _{t}u\right\vert ^{2}\leq \frac{2\zeta }{r+1}\omega
\Phi \left\vert \partial _{t}u\right\vert ^{r+1}+\frac{r-1}{r+1}\zeta ^{-%
\frac{2}{r-1}}\omega ^{-\frac{2}{r-1}}\rho ^{\frac{r+1}{r-1}}S^{\beta -\frac{%
2}{r-1}}.
\end{equation*}%
We choose $\zeta =\frac{\left( r+1\right) \vartheta }{8\kappa }$. By finite
speed of propagation (Corollary \ref{corollary support}), the support of $%
u\left( s\right) $ is contained in $B_{R_{1}+s}$, so that, integrating $a$
times the previous inequality over $\Omega $,%
\begin{equation*}
\kappa \dint_{\Omega }a\phi \left\vert \partial _{t}u\right\vert ^{2}dx\leq 
\frac{\vartheta }{4}\omega \Phi \dint_{\Omega }a\left\vert \partial
_{t}u\right\vert ^{r+1}dx+C\left\Vert a\right\Vert _{L^{\infty }}\left(
R_{1}+s\right) ^{d}\omega ^{-\frac{2}{r-1}}\rho ^{\frac{r+1}{r-1}}S^{\beta -%
\frac{2}{r-1}}.
\end{equation*}%
Since $S\left( s\right) \geq \Lambda \left( s\right) $, $\beta -\frac{2}{r-1}%
<0$ and $\left( R_{1}+s\right) ^{d}\leq \left( 1+R_{1}\right) ^{d}\left(
1+s\right) ^{d}$, integrating in time gives $\left( \ref{poly 2}\right) $.

2. We have $r+1<2r<p$. Let $\theta =\frac{p-2r}{p-r-1}\in \left( 0,1\right) $%
, so that $1-\theta =\frac{r-1}{p-r-1}$. By H\"{o}lder's inequality,%
\begin{equation*}
\dint_{\Omega }a\left\vert \partial _{t}u\right\vert ^{2r}dx\leq \left(
\dint_{\Omega }a\left\vert \partial _{t}u\right\vert ^{r+1}dx\right)
^{\theta }\left( \dint_{\Omega }a\left\vert \partial _{t}u\right\vert
^{p}dx\right) ^{1-\theta }.
\end{equation*}%
Let $\zeta >0$. By Young's inequality,%
\begin{equation*}
\omega ^{2}\phi \dint_{\Omega }a\left\vert \partial _{t}u\right\vert
^{2r}dx\leq \theta \zeta \omega \Phi \dint_{\Omega }a\left\vert \partial
_{t}u\right\vert ^{r+1}dx+\left( 1-\theta \right) \zeta ^{-\frac{p-2r}{r-1}%
}\omega ^{\frac{p-2}{r-1}}\rho ^{\frac{p-r-1}{r-1}}S^{\beta -\frac{p-2r}{r-1}%
}\left\Vert a\right\Vert _{L^{\infty }}\left\Vert \partial _{t}u\right\Vert
_{L^{p}}^{p},
\end{equation*}%
where we have used $\left( \omega ^{2-\theta }\phi \Phi ^{-\theta }\right) ^{%
\frac{1}{1-\theta }}=\omega ^{\frac{p-2}{r-1}}\rho ^{\frac{p-r-1}{r-1}%
}S^{\beta -\frac{p-2r}{r-1}}$. We choose $\zeta =\frac{\vartheta }{4\kappa
\theta }$. Since $S\left( s\right) \geq \Lambda \left( s\right) $ and $\beta
-q<0$, we have $\left( S\left( s\right) \right) ^{\beta -q}\leq \left(
\Lambda \left( s\right) \right) ^{\gamma -1-q}$, so that the integral in
time of the last term is bounded by $C\left\Vert a\right\Vert _{L^{\infty
}}J_{2}\left( \gamma \right) \left\Vert \partial _{t}u\right\Vert
_{L^{\infty }\left( \mathbb{R}_{+},L^{p}\right) }^{p}$. Using $\left( \ref%
{Lp bound}\right) $, we obtain $\left( \ref{poly1}\right) $.
\end{proof}

\subsection{End of the proof of Theorem 1}

Let $\left( u_{0},u_{1}\right) $ be as in Theorem \ref{main theorem} and let 
$u$ be the corresponding solution of $\left( \ref{system intro}\right) $. We
fix $T=T_{\ast }+1$, $R_{0}=r_{0}+1$ and%
\begin{equation*}
\delta =\frac{c}{2K_{2}},
\end{equation*}%
where $K_{2}=\frac{k_{2}}{2}\left( 5+L_{0}^{2}\right) $ only depends on $r$
and on $\rho $ (through $L_{0}$). Let $C_{obs}$ and $t_{0}$ be the constants
given by Corollary \ref{proposition onservability global} for these values
of $T,\delta ,R_{0},\beta $. We then choose%
\begin{equation*}
\begin{array}{c}
\medskip k_{1}=\max \left( k_{2}+2K_{2}C_{obs},\frac{k_{2}^{2}}{k}\right)
,\quad \kappa =K_{1}+K_{2}C_{obs}\left( 1+\left\Vert a\right\Vert
_{L^{\infty }}\right) , \\ 
R=\max \left( 1,\rho \left( 0\right) \frac{k_{2}}{k}\sqrt{8C_{P}}\right) ,%
\end{array}%
\end{equation*}%
with $K_{1}=4k_{1}+\frac{5}{2}k_{2}$. All these constants depend only on $%
d,r,\gamma ,p,\Omega ,a$ and $\omega $. For the reader's convenience, we
list them below.

\begin{center}
\begin{tabular}{|l|l|l|}
\hline
Constant & Depends on & Defined in \\ \hline
$\mu ,\epsilon ,\vartheta ,k,c,k_{2},k_{3}$ & $r,\gamma $ & $\left( \ref{mu}%
\right) $, $\left( \ref{constants}\right) $ \\ \hline
$L_{0}$ & $\rho \left( 0\right) ,\rho ^{\prime }\left( 0\right) $ & $\left( %
\ref{L0}\right) $ \\ \hline
$C_{P}$ & $\Omega ,r_{0}$ & $\left( \ref{Poincare}\right) $ \\ \hline
$K$ & $M,\rho \left( 0\right) $ & Lemma \ref{lemma weight} \\ \hline
$K_{2},\delta $ & $r,\gamma ,L_{0}$ & Proposition \ref{lemma xt log copy(2)}%
, Section 3.4 \\ \hline
$C_{obs},t_{0}$ & $T,\delta ,R_{0},\beta ,\rho ,\Omega ,a$ & Corollary \ref%
{proposition onservability global} \\ \hline
$k_{1},K_{1},\kappa $ & $k,k_{2},K_{2},C_{obs},\left\Vert a\right\Vert
_{L^{\infty }}$ & Section 3.4 \\ \hline
$R$ & $\rho \left( 0\right) ,k,k_{2},C_{P}$ & Section 3.4 \\ \hline
$C_{1},C_{2}$ & $\kappa ,\vartheta ,d,r,p,a,\omega $ & Lemma \ref{Lemma
estimate 2 and 2r} \\ \hline
$C_{3},\kappa _{3}$ & all of the above & $\left( \ref{Xt bound}\right) $, $%
\left( \ref{integral energy estimate}\right) $ \\ \hline
\end{tabular}
\end{center}

The function $f=-a\omega \left\vert \partial _{t}u\right\vert ^{r-1}\partial
_{t}u$ belongs to $L_{loc}^{2}\left( \mathbb{R}_{+},L^{2}\left( \Omega
\right) \right) $ by Lemma \ref{lemma high energy}, and $\left\vert
f\right\vert ^{2}\leq \left\Vert a\right\Vert _{L^{\infty }}a\omega
^{2}\left\vert \partial _{t}u\right\vert ^{2r}$. Since $B_{r_{0}}\subset
B_{R_{0}}$, Corollary \ref{proposition onservability global} gives, for all $%
t\geq t_{0},$%
\begin{equation*}
\begin{array}{l}
\medskip K_{2}\dint_{t}^{t+T}\dint_{\Omega \cap B_{r_{0}}}\phi \left(
\left\vert u\right\vert ^{2}+\left\vert \partial _{t}u\right\vert
^{2}\right) dxds\leq K_{2}C_{obs}\dint_{t}^{t+T}\dint_{\Omega }\phi a\left(
\left\vert \partial _{t}u\right\vert ^{2}+\left\Vert a\right\Vert
_{L^{\infty }}\omega ^{2}\left\vert \partial _{t}u\right\vert ^{2r}\right)
dxds \\ 
+K_{2}C_{obs}\dint_{t}^{t+T}\dint_{\Omega }\frac{\left( \phi ^{\prime
}\right) ^{2}}{\phi }a\left\vert u\right\vert ^{2}dxds+\frac{c}{2}%
\dint_{t}^{t+T}\dint_{\Omega }\phi \left( \left\vert \nabla u\right\vert
^{2}+\left\vert \partial _{t}u\right\vert ^{2}\right) dxds.%
\end{array}%
\end{equation*}%
Combining this inequality with $\left( \ref{Xt theorem 2}\right) $ (with $%
\tau =T$) and using $\frac{k_{1}-k_{2}}{2}\geq K_{2}C_{obs}$, we get%
\begin{equation}
\begin{array}{l}
\medskip X\left( t+T\right) -X\left( t\right) +\frac{c}{2}%
\dint_{t}^{t+T}\dint_{\Omega }\left( \left\vert \nabla u\right\vert
^{2}+\left\vert \partial _{t}u\right\vert ^{2}\right) \phi dxds+\vartheta
\dint_{t}^{t+T}\dint_{\Omega }\omega \Phi a\left\vert \partial
_{t}u\right\vert ^{r+1}dxds \\ 
\leq \kappa \dint_{t}^{t+T}\dint_{\Omega }a\phi \left( \left\vert \partial
_{t}u\right\vert ^{2}+\omega ^{2}\left\vert \partial _{t}u\right\vert
^{2r}\right) dxds,%
\end{array}
\label{XT estimate proof thm 1}
\end{equation}%
for all $t\geq t_{0}$. Let $n_{0}$ be the smallest integer such that $%
n_{0}T\geq t_{0}$, and let $n>n_{0}$. Summing $\left( \ref{XT estimate proof
thm 1}\right) $ with $t=iT$, $i=n_{0},\ldots ,n-1$, and using Lemma \ref%
{Lemma estimate 2 and 2r} with $\tau _{1}=n_{0}T$, $\tau _{2}=nT$, we get%
\begin{equation}
X\left( nT\right) +\frac{c}{2}\dint_{n_{0}T}^{nT}\dint_{\Omega }\left(
\left\vert \nabla u\right\vert ^{2}+\left\vert \partial _{t}u\right\vert
^{2}\right) \phi dxds\leq X\left( n_{0}T\right) +C_{1}\left( 1+R_{1}\right)
^{d}J_{1}\left( \gamma \right) +C_{2}J_{2}\left( \gamma \right) \mathcal{E}%
_{1}^{\frac{p}{2}}.  \label{pr thm 1}
\end{equation}%
By $\left( \ref{Xt positive}\right) $ and the choice of $R$, $X\left(
nT\right) \geq 0$. By $\left( \ref{Xt bound}\right) $,%
\begin{equation}
X\left( n_{0}T\right) \leq C_{3}\left( \left( 1+n_{0}T\right) E_{u}\left(
0\right) +\left\Vert u_{0}\right\Vert _{L^{2}}^{2}+\left\Vert
u_{0}\right\Vert _{L^{r+1}}^{r+1}\right) +kR^{\beta +1}E_{u}\left( 0\right) .
\label{pr thm 2}
\end{equation}%
Moreover, by $\left( \ref{energy estimate intro}\right) $ and $\phi \leq
\rho \left( 0\right) ,$%
\begin{equation}
\dint_{0}^{n_{0}T}\dint_{\Omega }\left( \left\vert \nabla u\right\vert
^{2}+\left\vert \partial _{t}u\right\vert ^{2}\right) \phi dxds\leq
2n_{0}T\rho \left( 0\right) E_{u}\left( 0\right) .  \label{pr thm 3}
\end{equation}%
Combining $\left( \ref{pr thm 1}\right) ,~\left( \ref{pr thm 2}\right) $ and 
$\left( \ref{pr thm 3}\right) $, we obtain%
\begin{equation}
\dint_{0}^{nT}\dint_{\Omega }\left( \left\vert \nabla u\right\vert
^{2}+\left\vert \partial _{t}u\right\vert ^{2}\right) \phi dxds\leq \kappa
_{3}\left( E_{u}\left( 0\right) +\left\Vert u_{0}\right\Vert
_{L^{2}}^{2}+\left\Vert u_{0}\right\Vert _{L^{r+1}}^{r+1}+\left(
1+R_{1}\right) ^{d}+\mathcal{E}_{1}^{\frac{p}{2}}\right) ,
\label{integral energy estimate}
\end{equation}%
for all $n>n_{0}$, where $\kappa _{3}>0$ depends neither on $n$, nor on $%
R_{1}$, nor on the initial data.

Now let $t>0$ and choose $n>n_{0}$ such that $nT\geq t$. By $\left( \ref%
{energy thm 2}\right) $ with $s=0$,%
\begin{equation*}
\left( S\left( t\right) \right) ^{\gamma }E_{u}\left( t\right) =E_{\Phi
}\left( u\right) \left( t\right) \leq R^{\gamma }E_{u}\left( 0\right) +\frac{%
\gamma }{2}\dint_{0}^{nT}\dint_{\Omega }\left( \left\vert \nabla
u\right\vert ^{2}+\left\vert \partial _{t}u\right\vert ^{2}\right) \phi dxds.
\end{equation*}%
Since $S\left( t\right) =R+\int_{0}^{t}\rho \geq 1+\int_{0}^{t}\rho $, using 
$\left( \ref{integral energy estimate}\right) $ we conclude that%
\begin{equation}
E_{u}\left( t\right) \leq C\left( 1+\int_{0}^{t}\rho \left( s\right)
ds\right) ^{-\gamma }\left( E_{u}\left( 0\right) +\left\Vert
u_{0}\right\Vert _{L^{2}}^{2}+\left\Vert u_{0}\right\Vert
_{L^{r+1}}^{r+1}+\left( 1+R_{1}\right) ^{d}+\mathcal{E}_{1}^{\frac{p}{2}%
}\right) ,  \label{proof energy inequality}
\end{equation}%
with $C=R^{\gamma }+\frac{\gamma }{2}\kappa _{3}$. The estimate is trivial
for $t=0$. This completes the proof of Theorem \ref{main theorem}. $\square $

\section*{Statement on the use of AI tools}

During the preparation of this work the author used Claude (Anthropic) in
order to revise the presentation and search the related literature. After
using this tool, the author reviewed and edited the content as needed and
takes full responsibility for the content of the publication.

\end{document}